\documentclass[11pt,a4paper]{article}

\usepackage[T1]{fontenc}
\usepackage[utf8]{inputenc}
\usepackage{lmodern}
\usepackage[margin=2.5cm]{geometry}
\usepackage{amsmath, amssymb, amsthm, mathtools, enumitem}
\usepackage{cite}
\usepackage{xcolor}
\usepackage[hidelinks]{hyperref}
\usepackage{xurl}
\usepackage{tikz}
\usepackage{bm}

\usepackage{listings}
\newtheorem{theorem}{Theorem}[section]
\newtheorem{lemma}[theorem]{Lemma}
\newtheorem{proposition}[theorem]{Proposition}
\newtheorem{corollary}[theorem]{Corollary}
\newtheorem{problem}[theorem]{Problem}

\newcommand{\diam}{\operatorname{diam}}
\newcommand{\dist}{\operatorname{dist}}
\newcommand{\ecc}{\operatorname{ecc}}

\newcommand{\arxiv}[2]{\href{https://arxiv.org/abs/#1}{\texttt{arXiv:#1}} \texttt{[#2]}}
\newcommand{\doi}[1]{\url{https://doi.org/#1}}

\let\le=\leqslant
\let\ge=\geqslant

\usepackage{authblk}

\title{Maximum number of spanning trees in triangle-free\\graphs with a prescribed order and diameter}

\author[1]{Ivan Damnjanović\thanks{Corresponding author. Email address: \texttt{ivan.damnjanovic@turing.mi.sanu.ac.rs}.}}
\author[2]{Jon A.~Maccarello\thanks{Email address: \texttt{jon.maccarello@gmail.com}.}}
\author[1]{Žarko Ranđelović\thanks{Email address: \texttt{zarko.randjelovic@turing.mi.sanu.ac.rs}.}}

\affil[1]{Mathematical Institute of the Serbian Academy of Sciences and Arts, Belgrade, Serbia}
\affil[2]{Independent researcher, East Setauket, NY, United States}

\date{}

\begin{document}

\maketitle

\begin{abstract}
The problem of maximizing the number of spanning trees among bipartite graphs of prescribed order and diameter was recently solved. We consider the corresponding problem for triangle-free graphs and prove that every maximizer is bipartite. Consequently, for every admissible pair of parameters, the triangle-free and bipartite problems have exactly the same maximizers.
\end{abstract}



\section{Introduction}

A \emph{spanning tree} of a graph is a spanning subgraph that is a tree. The number of spanning trees is a classical graph invariant. By Kirchhoff's matrix--tree theorem~\cite{Kirchhoff1847}, this number equals any cofactor of the Laplacian matrix of the graph and can therefore be computed in polynomial time. For proofs of the matrix--tree theorem and its formulation in terms of the Laplacian eigenvalues, see, for example, \cite{Biggs1993, BrouHae2012, CvetDoobSachs1980, GodRoyle2001, Moon1970}. The number of spanning trees also plays an important role in the study of network reliability~\cite{Colbourn1987, BoeschSatSuf2009}, since the spanning trees of a network are precisely its minimal sets of links that keep all the nodes connected.

A natural extremal problem is to determine the maximum number of spanning trees among graphs in a given class and to characterize all graphs attaining this maximum. In particular, the problem has been extensively studied over graphs with a prescribed order and size, where it arises in the design of reliable networks~\cite{PeBoeschSuf1998} and in the theory of optimal experimental designs~\cite{Cheng1981}. Kelmans and Chelnokov~\cite{KelChel1974} and Shier~\cite{Shier1974} showed that the graphs obtained from a complete graph by deleting the edges of a matching are maximizers for their order and size. More general results for dense graphs were obtained in \cite{Kelmans1996, PeBoeschSuf1998}, and although infinitely many further maximizers were constructed in \cite{PeRod2002, RoPe2026}, the characterization for arbitrary order and size remains open. Grimmett~\cite{Grimmett1976} gave an upper bound on the number of spanning trees in terms of the order, size and maximum vertex degree, while Grone and Merris~\cite{GroneMer1988} obtained an upper bound involving all the vertex degrees. McKay~\cite{McKay1983} determined the optimal exponential growth rate of the number of spanning trees in regular graphs of fixed degree at least three.

For bipartite graphs, Ehrenborg and van Willigenburg~\cite{EhWil2004} showed that the number of spanning trees of a Ferrers graph equals the product of its vertex degrees divided by the product of the sizes of its two parts. In 2006, Ehrenborg conjectured that the same expression is an upper bound on the number of spanning trees of every bipartite graph \cite{Slone2016}. Ho~\cite{Ho2026} recently proved the conjecture and showed that, among connected bipartite graphs, equality holds precisely for Ferrers graphs.

For connected graphs with a prescribed order and matching number, Feng, Xu, Das, Ilić and Yu \cite{FengXuDasIYu2016} determined the maximum number of spanning trees for several ranges of the matching number, and Liu, Zhang and Das~\cite{LiuZhangDas2021} settled the remaining cases. Li, Shiu and Chang~\cite{LiShiuChang2010} characterized the maximizers among graphs with a prescribed order and vertex or edge connectivity. The maximizers among the graphs with a prescribed order, minimum degree and vertex or edge connectivity were determined in~\cite{XuXuDam2026}, where the analogous problem for bipartite graphs with a prescribed order and vertex or edge connectivity was also solved.

We study the problem of maximizing the number of spanning trees among graphs of prescribed order and diameter within a given class. Adding an edge to a connected graph increases the number of spanning trees, but it may also decrease the diameter, so a prescribed diameter genuinely restricts the number of spanning trees. For $d \ge 2$ and $n \ge d + 1$, let $\mathcal{G}(n, d)$ be the set of graphs of order $n$ and diameter $d$, and let $\mathcal{B}(n, d) \subseteq \mathcal{G}(n, d)$ be its subset formed by the bipartite graphs. For all $d \ge 2$ and $n \ge d + 1$, the maximum number of spanning trees over $\mathcal{B}(n, d)$, together with all the extremal graphs, was determined in \cite{XuDamXu2026}, where the corresponding problem over $\mathcal{G}(n, d)$ was also posed.

We now introduce the notation needed to state the main result of \cite{XuDamXu2026}. For $d \ge 1$ and $n_1, n_2, \ldots, n_{d + 1} \ge 1$, let $\overline{\mathcal{K}}(n_1, n_2, \ldots, n_{d + 1})$ be the graph obtained from the path $v_1 v_2 \cdots v_{d + 1}$ by replacing each vertex $v_i$ with an independent set of order $n_i$, and by joining every vertex of the set that replaces $v_i$ with every vertex of the set that replaces $v_{i + 1}$, for each $i \in \{1, 2, \ldots, d\}$. For every $d \ge 2$ and all $n_1, n_2, \ldots, n_{d + 1} \ge 1$, the graph $\overline{\mathcal{K}}(n_1, n_2, \ldots, n_{d + 1})$ is connected and has diameter $d$.

For a value $a$ and a positive integer $k$, we write $a^{(k)}$ for $k$ consecutive entries of a sequence that are all equal to $a$. For example, $\overline{\mathcal{K}}(1^{(3)}, 4, 1^{(2)})$ stands for $\overline{\mathcal{K}}(1, 1, 1, 4, 1, 1)$. The main result of \cite{XuDamXu2026} can now be stated as follows.

\begin{theorem}[\hspace{1sp}{\cite[Theorems~1.1 and~1.2, and Table~1]{XuDamXu2026}}]
Let $d \ge 2$ and $n \ge d + 1$, and put $w \coloneqq n - d - 1$. Then the graphs that maximize the number of spanning trees over $\mathcal{B}(n, d)$ are given in Table~\ref{tab:bipartite}.
\end{theorem}

\begin{table}[t]
\centering
\renewcommand{\arraystretch}{1.6}
\begin{tabular}{|l|l|}
\hline
Case & Extremal graphs \\
\hline
\hline
$d = 2$ & $K_{\lfloor \frac{n}{2} \rfloor, \lceil \frac{n}{2} \rceil}$ \\
\hline
$d = 3$ & $K_{\lfloor \frac{n}{2} \rfloor, \lceil \frac{n}{2} \rceil} - e$ \\
\hline
$d \ge 4$ and $w = 0$ & $P_{d + 1}$ \\
\hline
$d \ge 4$ and $w = 1$ &
\begin{tabular}[c]{@{}l@{}}$\overline{\mathcal{K}}\big(1^{(k)}, 2, 1^{(d - k)}\big)$\\ for $1 \le k \le d - 1$\end{tabular} \\
\hline
$d \ge 4$ and $w = 2$ &
\begin{tabular}[c]{@{}l@{}}$\overline{\mathcal{K}}\big(1^{(k)}, 2, 2, 1^{(d - 1 - k)}\big)$\\ for $1 \le k \le d - 2$\end{tabular} \\
\hline
\begin{tabular}[c]{@{}l@{}}$d = 4$ and $w \ge 3$, or\\ $d \ge 5$, $w \ge 3$ and $w \ne 10$\end{tabular} &
\begin{tabular}[c]{@{}l@{}}$\overline{\mathcal{K}}\big(1^{(k)}, \lfloor \frac{w + 1}{4} \rfloor + 1, \lfloor \frac{w}{2} \rfloor + 1, \lceil \frac{w}{4} \rceil + 1, 1^{(d - 2 - k)}\big)$\\ for $1 \le k \le d - 3$\end{tabular} \\
\hline
$d \ge 5$ and $w = 10$ &
\begin{tabular}[c]{@{}l@{}}$\overline{\mathcal{K}}\big(1^{(k)}, 2, 5, 5, 2, 1^{(d - 3 - k)}\big)$\\ for $1 \le k \le d - 4$\end{tabular} \\
\hline
\end{tabular}
\caption{The graphs that maximize the number of spanning trees over the set of bipartite graphs of diameter $d \ge 2$ and order $n \ge d + 1$, up to isomorphism. Here, $w \coloneqq n - d - 1$, and $K_{\lfloor \frac{n}{2} \rfloor, \lceil \frac{n}{2} \rceil} - e$ denotes the graph obtained from the complete bipartite graph $K_{\lfloor \frac{n}{2} \rfloor, \lceil \frac{n}{2} \rceil}$ by deleting one edge. In the last four rows, every admissible choice of $k$ yields an extremal graph.}
\label{tab:bipartite}
\end{table}

In the present paper, we consider a related extremal problem for triangle-free graphs. For $d \ge 2$ and $n \ge d + 1$, let $\mathcal{G}_3(n, d)$ be the set of triangle-free graphs of order $n$ and diameter $d$. Since every bipartite graph is triangle-free, we have $\mathcal{B}(n, d) \subseteq \mathcal{G}_3(n, d) \subseteq \mathcal{G}(n, d)$ for all $d \ge 2$ and $n \ge d + 1$. Here, we are interested in the following problem.

\begin{problem}\label{pr:main}
Determine the maximum number of spanning trees over all graphs in $\mathcal{G}_3(n, d)$, together with the corresponding extremal graphs.
\end{problem}

Problem~\ref{pr:main} is naturally related to Mantel's theorem, which states that every triangle-free graph of order $n$ has at most $\lfloor \frac{n^2}{4} \rfloor$ edges, with equality only for the complete bipartite graph $K_{\lfloor \frac{n}{2} \rfloor, \lceil \frac{n}{2} \rceil}$. Thus, among triangle-free graphs of a given order, the number of edges is maximized only by a bipartite graph. Since adding an edge to a connected graph increases its number of spanning trees, it is natural to ask whether bipartite graphs remain optimal when the number of spanning trees is maximized over triangle-free graphs with a prescribed order and diameter. For $d = 2$, the answer is affirmative. As observed by Xu, Dong and Xu~\cite{XuDongXu2026}, the graph $K_{\lfloor \frac{n}{2} \rfloor, \lceil \frac{n}{2} \rceil}$, which has diameter two, is the unique triangle-free graph of order $n \ge 3$ with the maximum number of spanning trees. Indeed, it is extremal among all graphs of its order and size~\cite{PeRod2002}, while by Mantel's theorem, every other connected triangle-free graph $G$ of order $n$ has fewer edges, so adding suitable edges to $G$ yields a graph of the same order and size as $K_{\lfloor \frac{n}{2} \rfloor, \lceil \frac{n}{2} \rceil}$ with more spanning trees than $G$. Our main result is the following theorem, which completely solves Problem~\ref{pr:main}.

\begin{theorem}\label{th:main}
Let $d \ge 2$ and $n \ge d + 1$. Then every graph that maximizes the number of spanning trees over $\mathcal{G}_3(n, d)$ is bipartite.
\end{theorem}

\noindent
Thus, the graphs listed in Table~\ref{tab:bipartite} are precisely the maximizers over $\mathcal{G}_3(n, d)$.

In \cite{XuDamXu2026}, the problem over $\mathcal{B}(n, d)$ was reduced to maximizing the number of spanning trees of $\overline{\mathcal{K}}(n_1, n_2, \ldots, n_{d + 1})$ over all $(d + 1)$-tuples of positive integers with sum $n$, and this optimization proved considerably involved. In contrast, our proof of Theorem~\ref{th:main} relies on upper bounds on the number of spanning trees in terms of the vertex degrees, the total number of edges and the number of edges between consecutive distance layers. We split the proof into two cases, depending on whether the diameter is at most six or at least seven. In the first case, we compare each nonbipartite triangle-free graph directly with a suitable bipartite graph, while in the second case, we first reduce the problem to 2-connected graphs and then carry out the comparison for them.

The rest of the paper is organized as follows. In Section~\ref{sc:prelim}, we fix the notation and gather several auxiliary results, while Section~\ref{sc:trees} presents the upper bounds on the number of spanning trees that are used in the subsequent sections. Sections~\ref{sc:medium} and~\ref{sc:large} establish Theorem~\ref{th:main} for diameters at most six and at least seven, respectively. Section~\ref{sc:conclusion} concludes the paper.

\section{Preliminaries}\label{sc:prelim}

In this section, we introduce the notation and gather several auxiliary results used throughout the paper. Let $\mathbb{N}$ denote the set of positive integers and let $\mathbb{N}_0$ denote the set of nonnegative integers. For each $x \in \mathbb{N}_0$, let $[x] \coloneqq \{1, 2, \ldots, x\}$, so that $[0] = \varnothing$.

All graphs considered in this paper are finite and undirected. Unless otherwise stated, they are simple. For a graph $G$, we denote its vertex set, edge set and number of spanning trees by $V(G)$, $E(G)$ and $\tau(G)$, respectively. Let $A(G)$ denote the adjacency matrix of $G$, let $D(G)$ denote the diagonal matrix of its vertex degrees, and let $L(G) \coloneqq D(G) - A(G)$ denote its \emph{Laplacian matrix}.

For a graph $G$ and a vertex $v \in V(G)$, let $N_G(v)$ denote the neighborhood of $v$ in $G$, and let $\deg_G(v) \coloneqq |N_G(v)|$ denote the \emph{degree} of $v$ in $G$. We write $\pi(G) \coloneqq \prod_{v \in V(G)} \deg_G(v)$ for the product of the vertex degrees of $G$. For $X \subseteq V(G)$, let $G[X]$ denote the subgraph of $G$ induced by $X$, and let $e_G(X)$ denote the number of edges of $G$ with both endpoints in $X$. For $X, Y \subseteq V(G)$, let $e_G(X, Y)$ denote the number of edges of $G$ with one endpoint in $X$ and the other in $Y$.

For a graph $G$, we denote the distance between vertices $u, v \in V(G)$ by $\dist_G(u, v)$, and regard it as infinite if $u$ and $v$ lie in different components of $G$. The \emph{eccentricity} of $v \in V(G)$ is $\ecc_G(v) \coloneqq \max_{u \in V(G)} \dist_G(v, u)$, while the \emph{diameter} of $G$ is $\diam(G) \coloneqq \max_{v \in V(G)} \ecc_G(v)$. We omit the subscript $G$ in the notation above whenever the graph is clear from context. A shortest path in $G$ between two vertices at distance $\diam(G)$ is a \emph{diametral path} of $G$. For a connected graph $G$, we call $w(G) \coloneqq |V(G)| - \diam(G) - 1$ the \emph{excess} of $G$. Since a diametral path has $\diam(G) + 1$ vertices, the excess is the number of vertices outside any fixed diametral path.

For a connected graph $G$ and a vertex $v \in V(G)$, we call the sets $V_i \coloneqq \{u \in V(G) : \dist_G(v, u) = i\}$, for $i \in \{0, 1, 2, \ldots, \ecc_G(v)\}$, the \emph{distance layers} of $G$ from $v$. Each edge of $G$ lies within one layer or joins two consecutive layers, and for each $i \in [\ecc_G(v)]$, every vertex of $V_i$ has a neighbor in $V_{i - 1}$.

Recall that for any $d \in \mathbb{N}$ and $n_1, n_2, \ldots, n_{d + 1} \in \mathbb{N}$, the blow-up $\overline{\mathcal{K}}(n_1, n_2, \ldots, n_{d + 1})$ is obtained from the path $v_1 v_2 \cdots v_{d + 1}$ by replacing each vertex $v_i$ with an independent set of order $n_i$, and by joining every vertex of the set that replaces $v_i$ with every vertex of the set that replaces $v_{i + 1}$, for each $i \in [d]$. The resulting graph is connected and bipartite and has order $\sum_{i = 1}^{d + 1} n_i$. If $d \ge 2$, its diameter is $d$. We need the following lemma, which is a reformulation of \cite[Corollary~2.2]{XuDamXu2026}. It also follows from the proof of a theorem of Zhou and Bu~\cite[Theorem~6.22]{ZhouBu2021} on the number of spanning trees of generalized join graphs, since this proof does not use the connectivity of the graphs that replace the vertices; see~\cite{XuXuDam2026}.

\begin{lemma}[\hspace{1sp}{\cite[Corollary~2.2]{XuDamXu2026}}]\label{lm:blowup}
For any $d \in \mathbb{N}$ and $n_1, n_2, \ldots, n_{d + 1} \in \mathbb{N}$, we have
\[
    \tau\big(\overline{\mathcal{K}}(n_1, n_2, \ldots, n_{d + 1})\big) = \prod_{i = 2}^{d} n_i \cdot \prod_{i = 1}^{d + 1} (n_{i - 1} + n_{i + 1})^{n_i - 1},
\]
where $n_0 = n_{d + 2} = 0$.
\end{lemma}

In the proof of Theorem~\ref{th:main} for $d \ge 4$, we use certain blow-ups of $P_5$ listed in Table~\ref{tab:bipartite}. For $w \in \mathbb{N}_0$, let $F_w \coloneqq \overline{\mathcal{K}}(1, \lfloor \frac{w + 1}{4} \rfloor + 1, \lfloor \frac{w}{2} \rfloor + 1, \lceil \frac{w}{4} \rceil + 1, 1)$. In the following lemma, we provide a lower bound on the number of spanning trees of $F_w$.

\begin{lemma}\label{lm:Dw}
For every $w \in \mathbb{N}_0$, we have
\begin{equation}\label{eq:Dwclaim}
    \tau(F_w) \ge \frac{w + 1}{8} \left( \frac{w + 4}{2} \right)^{w + 2} .
\end{equation}
\end{lemma}

\begin{proof}
The integers $\left\lfloor \frac{w + 1}{4} \right\rfloor$ and $\left\lceil \frac{w}{4} \right\rceil$ differ by at most one and sum to $\left\lceil \frac{w}{2} \right\rceil$. Since any two integers with sum $x$ that differ by at most one have product at least $\frac{x^2 - 1}{4}$, Lemma~\ref{lm:blowup} gives
\begin{align}
    \tau(F_w) &= \left( \left\lfloor \frac{w + 1}{4} \right\rfloor + 1 \right) \left( \left\lceil \frac{w}{4} \right\rceil + 1 \right) \left( \left\lfloor \frac{w}{2} \right\rfloor + 1 \right) \left( \left\lfloor \frac{w}{2} \right\rfloor + 2 \right)^{\left\lceil \frac{w}{2} \right\rceil} \left( \left\lceil \frac{w}{2} \right\rceil + 2 \right)^{\left\lfloor \frac{w}{2} \right\rfloor} \notag\\
    &\ge \frac{1}{4} \left( \left\lceil \frac{w}{2} \right\rceil + 1 \right) \left( \left\lceil \frac{w}{2} \right\rceil + 3 \right) \left( \left\lfloor \frac{w}{2} \right\rfloor + 1 \right) \left( \left\lfloor \frac{w}{2} \right\rfloor + 2 \right)^{\left\lceil \frac{w}{2} \right\rceil} \left( \left\lceil \frac{w}{2} \right\rceil + 2 \right)^{\left\lfloor \frac{w}{2} \right\rfloor} . \label{eq:Dwbound}
\end{align}
We now split the proof into two cases, depending on the parity of $w$.

\medskip\noindent
\textbf{Case 1:} $w$ is even.

In this case, \eqref{eq:Dwbound} becomes
\[
    \tau(F_w) \ge \frac{(w + 2)^2 (w + 6)}{32} \left( \frac{w + 4}{2} \right)^w ,
\]
while the right-hand side of \eqref{eq:Dwclaim} equals $\frac{(w + 1)(w + 4)^2}{32} \left( \frac{w + 4}{2} \right)^w$. The inequality \eqref{eq:Dwclaim} now follows by observing that
\[
    (w + 2)^2 (w + 6) - (w + 1)(w + 4)^2 = w^2 + 4w + 8 > 0 .
\]

\medskip\noindent
\textbf{Case 2:} $w$ is odd.

In this case, \eqref{eq:Dwbound} becomes
\[
    \tau(F_w) \ge \frac{(w + 1)(w + 3)(w + 7)}{32} \left( \frac{w + 3}{2} \right)^{\frac{w + 1}{2}} \left( \frac{w + 5}{2} \right)^{\frac{w - 1}{2}} .
\]
Since $(w + 3)(w + 5) = (w + 4)^2 - 1$, Bernoulli's inequality gives
\begin{align*}
    \left( \frac{w + 3}{2} \right)^{\frac{w + 1}{2}} \left( \frac{w + 5}{2} \right)^{\frac{w - 1}{2}} &= \frac{w + 3}{2} \left( \frac{w + 4}{2} \right)^{w - 1} \left( 1 - \frac{1}{(w + 4)^2} \right)^{\frac{w - 1}{2}}\\
    &\ge \frac{w + 3}{2} \left( \frac{w + 4}{2} \right)^{w - 1} \left( 1 - \frac{w - 1}{2(w + 4)^2} \right) .
\end{align*}
Moreover, the right-hand side of \eqref{eq:Dwclaim} equals $\frac{(w + 1)(w + 4)^3}{64} \left( \frac{w + 4}{2} \right)^{w - 1}$, so it suffices to show that
\begin{equation}\label{eq:Dwodd}
    (w + 3)^2 (w + 7) \left( 1 - \frac{w - 1}{2(w + 4)^2} \right) \ge (w + 4)^3 .
\end{equation}
Since $(w + 3)^2 < (w + 4)^2$, we have
\[
    (w + 3)^2 (w + 7) \left( 1 - \frac{w - 1}{2(w + 4)^2} \right) \ge (w + 3)^2 (w + 7) - \frac{(w + 7)(w - 1)}{2} = (w + 4)^3 + \frac{w^2 + 5}{2} ,
\]
which proves \eqref{eq:Dwodd}.
\end{proof}

Our proof of Theorem~\ref{th:main} also relies on the following result, which was obtained by Erd\H{o}s and Gallai and, independently, by Andr\'asfai; see~\cite[Lemma~1]{Erdos1962}.

\begin{lemma}[\hspace{1sp}{\cite[Lemma~1]{Erdos1962}}]\label{lm:nbmantel}
Every nonbipartite triangle-free graph of order $n \in \mathbb{N}$ has at most $\left\lfloor \frac{(n - 1)^2}{4} \right\rfloor + 1$ edges.
\end{lemma}

We conclude this section with the following simple observation on adding edges to a triangle-free graph.

\begin{lemma}\label{lm:disjointjoins}
Let $G$ be a triangle-free graph, and let $A_1, B_1, A_2, B_2, \ldots, A_\ell, B_\ell$ be pairwise disjoint independent sets of $G$ such that $\dist_G(u, v) \ge 3$ for all $i \in [\ell]$, $u \in A_i$ and $v \in B_i$. Then adding all the edges between $A_i$ and $B_i$ for every $i \in [\ell]$ yields a triangle-free graph.
\end{lemma}

\begin{proof}
Suppose that the resulting graph contains a triangle. Since $G$ is triangle-free, this triangle contains a new edge. If it contains exactly one new edge, then its other two edges form a path of length two in $G$ between a vertex of $A_i$ and a vertex of $B_i$ for some $i \in [\ell]$, which is impossible. Otherwise, the triangle contains at least two new edges. Choose two such edges, which necessarily share an endpoint. Since the sets $A_1, B_1, A_2, B_2, \ldots, A_\ell, B_\ell$ are pairwise disjoint, both edges join $A_i$ and $B_i$ for some $i \in [\ell]$. Then the third edge of the triangle lies within $A_i$ or within $B_i$, which is again impossible.
\end{proof}

\section{Upper bounds on the number of spanning trees}\label{sc:trees}

In the present section, we prove the upper bounds on the number of spanning trees that we need later. For a graph $G$ without isolated vertices, let $\mathcal{L}(G) \coloneqq D(G)^{-\frac{1}{2}} L(G) D(G)^{-\frac{1}{2}}$ denote the \emph{normalized Laplacian matrix} of $G$. In each row of $D(G)^{-1} L(G)$, the absolute values of the entries sum to two. Since $\mathcal{L}(G)$ is similar to this matrix, its spectral radius is at most two. Moreover, $\mathcal{L}(G)$ is congruent to $L(G)$, so Sylvester's law of inertia implies that $\mathcal{L}(G)$ is positive semidefinite and that the multiplicity of the eigenvalue zero equals the number of components of $G$. Thus, if $G$ has order $n$, then we can write the eigenvalues of $\mathcal{L}(G)$ as $0 = \lambda_1 \le \lambda_2 \le \cdots \le \lambda_n \le 2$, where $\lambda_2 > 0$ if and only if $G$ is connected. The following variant of the matrix--tree theorem, tailored to the normalized Laplacian matrix, is due to Chung~\cite{Chung2004}.

\begin{theorem}[\hspace{1sp}{\cite[Theorem~2]{Chung2004}}]\label{th:normalizedMTT}
Let $G$ be a connected graph of order $n \ge 2$ with $m$ edges, and let $0 = \lambda_1 < \lambda_2 \le \cdots \le \lambda_n$ be the eigenvalues of $\mathcal{L}(G)$. Then
\[
    \tau(G) = \frac{\pi(G)}{2m} \prod_{i = 2}^n \lambda_i .
\]
\end{theorem}

We now use Theorem~\ref{th:normalizedMTT} to obtain the following upper bound on the number of spanning trees of triangle-free graphs.

\begin{lemma}\label{lm:degprod}
Let $G$ be a connected triangle-free graph with $m \ge 1$ edges. Then
\begin{equation}\label{eq:degprod}
    \tau(G) \le \frac{\pi(G)}{m} .
\end{equation}
Moreover, equality holds in \eqref{eq:degprod} if and only if $G$ is a complete bipartite graph.
\end{lemma}

\begin{proof}
Let $n \coloneqq |V(G)|$ and let $0 = \lambda_1 < \lambda_2 \le \cdots \le \lambda_n \le 2$ be the eigenvalues of $\mathcal{L}(G)$. By Theorem~\ref{th:normalizedMTT}, it suffices to prove that $\prod_{i = 2}^n \lambda_i \le 2$. Observe that $I - \mathcal{L}(G) = D(G)^{-\frac{1}{2}} A(G) D(G)^{-\frac{1}{2}}$. Because $G$ has no loops and no closed walks of length three, the matrices $I - \mathcal{L}(G)$ and $(I - \mathcal{L}(G))^3$ both have zero diagonal. Since $\lambda_1 = 0$, it follows that
\begin{equation}\label{eq:traces}
    \sum_{i = 2}^n (1 - \lambda_i) = \sum_{i = 2}^n (1 - \lambda_i)^3 = -1 .
\end{equation}

Now, let $f(x) \coloneqq (1 - \ln 2) x^3 - x - \ln(1 - x)$ and $g(x) \coloneqq \frac{1}{1 - x} + 3 (1 - \ln 2) x$ for $x \in [-1, 1)$. Then $f(-1) = f(0) = 0$ and $f'(x) = x g(x)$ for each $x \in (-1, 1)$. Observe that $g$ is increasing, while $g(-1) = \frac{6 \ln 2 - 5}{2} < 0$ and $g(0) = 1 > 0$. Hence, $g$ has a unique zero $\xi \in (-1, 0)$. It follows that $f$ is increasing on $[-1, \xi]$, decreasing on $[\xi, 0]$ and increasing on $[0, 1)$. Therefore, $f(x) \ge 0$ for each $x \in [-1, 1)$, with equality if and only if $x \in \{-1, 0\}$.

Since $1 - \lambda_i \in [-1, 1)$ for every $i \in \{2, 3, \ldots, n\}$, we have $f(1 - \lambda_i) \ge 0$. Equivalently,
\begin{equation}\label{eq:fpos}
    (1 - \ln 2) (1 - \lambda_i)^3 - (1 - \lambda_i) - \ln \lambda_i \ge 0 .
\end{equation}
Summing \eqref{eq:fpos} over $i \in \{ 2, 3, \ldots, n \}$ and applying \eqref{eq:traces}, we obtain $\sum_{i = 2}^n \ln \lambda_i \le \ln 2$, which proves~\eqref{eq:degprod}.

Now, suppose that equality holds in \eqref{eq:degprod}. Then equality holds in \eqref{eq:fpos} for every $i \in \{2, 3, \ldots, n\}$, so $1 - \lambda_i \in \{-1, 0\}$. By \eqref{eq:traces}, exactly one of the numbers $1 - \lambda_2, 1 - \lambda_3, \ldots, 1 - \lambda_n$ equals $-1$, while all the others are zero. Since $1 - \lambda_1 = 1$, the symmetric matrix $I - \mathcal{L}(G)$ has exactly two nonzero eigenvalues, so it has rank two.

By way of contradiction, suppose that $G$ is not bipartite, and let $v_1 v_2 \cdots v_\ell v_1$ be a shortest odd cycle in $G$. Since $G$ is triangle-free, we have $\ell \ge 5$, and, by minimality, this cycle is an induced subgraph of $G$. Therefore, the columns of $I - \mathcal{L}(G)$ corresponding to $v_1$, $v_2$ and $v_3$ are linearly independent, which contradicts the fact that $I - \mathcal{L}(G)$ has rank two. Thus, $G$ is bipartite with some parts $X$ and $Y$. In this case, if two vertices of $X$ had distinct neighborhoods, then their columns, together with the column of any vertex of $Y$, would be linearly independent, which is impossible. Hence, all the vertices of $X$ have the same neighborhood, and analogously, all the vertices of $Y$ have the same neighborhood. Since $G$ is connected, it follows that $G$ is the complete bipartite graph with parts $X$ and $Y$.

Conversely, if $G$ is a complete bipartite graph with parts $X$ and $Y$, then $m = |X| |Y|$ and $\pi(G) = |X|^{|Y|} |Y|^{|X|}$, so Lemma~\ref{lm:blowup} gives
\[
    \tau(G) = |X|^{|Y| - 1} |Y|^{|X| - 1} = \frac{\pi(G)}{m} . \qedhere
\]
\end{proof}

Lemma~\ref{lm:degprod} extends a result of Bozkurt~\cite[Theorem~3]{Bozkurt2012}, who proved the same bound and characterized equality for connected bipartite graphs. Moreover, Kostochka~\cite{Kostochka1995} showed that every connected graph $G$ of order $n \ge 2$ without leaves satisfies $\tau(G) \le \frac{\pi(G)}{n - 1}$. Since such a graph is not a tree, it has at least $n$ edges, so for triangle-free graphs without leaves, Lemma~\ref{lm:degprod} is stronger. For bipartite graphs, an even stronger bound follows from the resolution of Ehrenborg's conjecture by Ho~\cite{Ho2026}.

Our next bound relies on the effect of vertex identification. Since the identification of two vertices may create parallel edges, we formulate this bound for multigraphs. For a loopless multigraph $G$, vertex degrees, the product $\pi(G)$ of the vertex degrees, the matrices $A(G)$, $D(G)$ and $L(G)$, and the number $\tau(G)$ of spanning trees are defined as for graphs, with each edge counted according to its multiplicity.

Let $G$ be a connected loopless multigraph, let $u, v \in V(G)$ be distinct, and let $G'$ be the multigraph obtained from $G$ by identifying $u$ and $v$ and deleting the resulting loops. If $G$ is regarded as an electrical network in which every edge has unit resistance, then $\frac{\tau(G')}{\tau(G)}$ is the effective resistance between $u$ and $v$, which goes back to Kirchhoff~\cite{Kirchhoff1847}. By Rayleigh's monotonicity principle~\cite{DoySnell1984}, adding edges to $G$ does not increase this ratio. Since identifying two vertices is a limit of adding parallel edges between them, identifying all the vertices other than $u$ and $v$ does not increase the ratio $\frac{\tau(G')}{\tau(G)}$ either.

For simple graphs, Coppersmith, Feige and Shearer~\cite{CopFeiShe1996} used this argument to show that $\frac{\tau(G')}{\tau(G)} \ge \frac{1}{\deg_G(u)} + \frac{1}{\deg_G(v)}$ if $u$ and $v$ are nonadjacent, and $\frac{\tau(G')}{\tau(G)} \ge \frac{1}{\deg_G(u) + 1} + \frac{1}{\deg_G(v) + 1}$ if $u$ and $v$ are adjacent. The same argument yields the inequality in the following lemma. We give a direct proof using only linear algebra.

\begin{lemma}\label{lm:identify}
Let $G$ be a connected loopless multigraph on at least three vertices, let $u, v \in V(G)$ be distinct, and let $G'$ be the multigraph obtained from $G$ by identifying $u$ and $v$ and deleting the resulting loops. Then
\begin{equation}\label{eq:identify}
    \frac{\tau(G)}{\pi(G)} \le \frac{\tau(G')}{\pi(G')} .
\end{equation}
Moreover, if $G$ is simple, then equality holds in \eqref{eq:identify} if and only if $N_G(u) = N_G(v)$.
\end{lemma}

\begin{proof}
Let $a \coloneqq \deg_G(u)$ and $b \coloneqq \deg_G(v)$, and let $c$ be the number of edges between $u$ and $v$ in $G$. In $G'$, the vertex obtained from $u$ and $v$ has degree $a + b - 2c$, which is positive since $G'$ is connected and has at least two vertices, while all the other vertices keep their degrees. Therefore,
\begin{equation}\label{eq:pidentify}
    \frac{\pi(G)}{\pi(G')} = \frac{ab}{a + b - 2c} .
\end{equation}

Let $U \coloneqq V(G) \setminus \{u, v\}$, let $K$ be the principal submatrix of $L(G)$ indexed by $U$, and let $\bm{s} \in \mathbb{R}^U$ be the restriction to $U$ of the column of $L(G)$ that corresponds to $u$. Since $K$ is a principal submatrix of the positive semidefinite matrix $L(G)$, it is also positive semidefinite. Furthermore, $K$ is obtained from $L(G')$ by deleting the row and the column of the identified vertex, so the matrix--tree theorem gives $\det K = \tau(G') > 0$. Thus, $K$ is positive definite. Deleting the row and column corresponding to $v$ from $L(G)$ and ordering the remaining vertices with $u$ first, we obtain the matrix $\left[ \begin{smallmatrix} a & \bm{s}^\intercal \\ \bm{s} & K \end{smallmatrix} \right]$, whose determinant equals $\tau(G)$ by the matrix--tree theorem. By the Schur determinant formula~\cite{HornZhang2005}, this determinant also equals $(a - \bm{s}^\intercal K^{-1} \bm{s}) \det K$, which gives $\tau(G) = \tau(G') \, (a - \bm{s}^\intercal K^{-1} \bm{s})$.

For each $\bm{\psi} \in \mathbb{R}^U$, let $\bm{\varphi}_{\bm{\psi}} \in \mathbb{R}^{V(G)}$ be the vector with $\bm{\varphi}_{\bm{\psi}}(u) = 1$ and $\bm{\varphi}_{\bm{\psi}}(v) = 0$ whose restriction to $U$ is $\bm{\psi}$. Then
\[
    \bm{\varphi}_{\bm{\psi}}^\intercal L(G) \bm{\varphi}_{\bm{\psi}} = a + 2 \bm{s}^\intercal \bm{\psi} + \bm{\psi}^\intercal K \bm{\psi} = (a - \bm{s}^\intercal K^{-1} \bm{s}) + (\bm{\psi} + K^{-1} \bm{s})^\intercal K (\bm{\psi} + K^{-1} \bm{s}) ,
\]
which implies
\begin{equation}\label{eq:energy}
    \frac{\tau(G)}{\tau(G')} = \min_{\bm{\psi} \in \mathbb{R}^U} \bm{\varphi}_{\bm{\psi}}^\intercal L(G) \bm{\varphi}_{\bm{\psi}} ,
\end{equation}
where the minimum is attained if and only if $K \bm{\psi} + \bm{s} = \bm{0}$.

Now, let $t \coloneqq \frac{a - c}{a + b - 2c}$, let $\widetilde{\bm{\psi}} \in \mathbb{R}^U$ be the vector with all entries equal to $t$, and let $\widetilde{\bm{\varphi}} \coloneqq \bm{\varphi}_{\widetilde{\bm{\psi}}}$. Since $\widetilde{\bm{\varphi}}^\intercal L(G) \widetilde{\bm{\varphi}}$ is the sum of $(\widetilde{\bm{\varphi}}(x) - \widetilde{\bm{\varphi}}(y))^2$ over all the edges $xy$ of $G$, counted with multiplicity, we have
\begin{equation}\label{eq:testvector}
    \widetilde{\bm{\varphi}}^\intercal L(G) \widetilde{\bm{\varphi}} = c + (a - c)(1 - t)^2 + (b - c) t^2 = \frac{ab - c^2}{a + b - 2c} .
\end{equation}
Therefore, \eqref{eq:energy}, \eqref{eq:testvector} and \eqref{eq:pidentify} give
\begin{equation}\label{eq:identifychain}
    \frac{\tau(G)}{\tau(G')} \le \frac{ab - c^2}{a + b - 2c} \le \frac{ab}{a + b - 2c} = \frac{\pi(G)}{\pi(G')} ,
\end{equation}
which proves \eqref{eq:identify}.

Suppose that $G$ is simple. Then, by \eqref{eq:energy} and \eqref{eq:identifychain}, equality holds in \eqref{eq:identify} if and only if $c = 0$ and $K \widetilde{\bm{\psi}} + \bm{s} = \bm{0}$. The equality $N_G(u) = N_G(v)$ implies $c = 0$, so we may assume that $c = 0$ and show that $K \widetilde{\bm{\psi}} + \bm{s} = \bm{0}$ if and only if $N_G(u) = N_G(v)$. Since $G$ is connected, we have $a, b \ge 1$, so $t = \frac{a}{a + b} \in (0, 1)$. For each $x \in U$, we obtain
\begin{equation}\label{eq:entries}
    (K \widetilde{\bm{\psi}} + \bm{s})(x) = (L(G) \widetilde{\bm{\varphi}})(x) = \sum_{y \in N_G(x)} (\widetilde{\bm{\varphi}}(x) - \widetilde{\bm{\varphi}}(y)) =
    \begin{cases}
        t - 1, & x \in N_G(u) \setminus N_G(v),\\
        t, & x \in N_G(v) \setminus N_G(u),\\
        2t - 1, & x \in N_G(u) \cap N_G(v),\\
        0, & \text{otherwise}.
    \end{cases}
\end{equation}
If $N_G(u) = N_G(v)$, then $a = b$, so $t = \frac{1}{2}$, and \eqref{eq:entries} gives $K \widetilde{\bm{\psi}} + \bm{s} = \bm{0}$. Otherwise, some $x \in U$ lies in exactly one of $N_G(u)$ and $N_G(v)$, and \eqref{eq:entries} gives $(K \widetilde{\bm{\psi}} + \bm{s})(x) \in \{t - 1, t\}$. Since $t \in (0, 1)$, both $t - 1$ and $t$ are nonzero, so $K \widetilde{\bm{\psi}} + \bm{s} \ne \bm{0}$.
\end{proof}

\noindent
By repeatedly applying Lemma~\ref{lm:identify}, we obtain the following upper bound.

\begin{lemma}\label{lm:normalizedcuts}
Let $G$ be a connected graph, let $\ell \in \mathbb{N}$, and suppose that $V(G) = V_0 \sqcup V_1 \sqcup \cdots \sqcup V_\ell$, where the sets $V_0, V_1, \ldots, V_\ell$ are nonempty and each edge of $G$ lies within one of them or joins two consecutive ones. For each $i \in [\ell]$, let $c_i \coloneqq e_G(V_{i - 1}, V_i)$, and let $c_i \coloneqq 0$ for $i \in \{ 0,  \ell + 1 \}$. Then
\begin{equation}\label{eq:cuts}
    \tau(G) \le \pi(G)\, \frac{\prod_{i = 1}^\ell c_i}{\prod_{i = 0}^\ell (c_i + c_{i + 1})} .
\end{equation}
Moreover, equality holds in \eqref{eq:cuts} if and only if the sets $V_0, V_1, \ldots, V_\ell$ are independent, and $V_{i - 1}$ and $V_i$ are completely joined for every $i \in [\ell]$.
\end{lemma}

\begin{proof}
Since $G$ is connected, we have $c_i \ge 1$ for each $i \in [\ell]$. Starting from $G$, we identify the vertices within each of the sets $V_0, V_1, \ldots, V_\ell$ one pair at a time, deleting the resulting loops after each identification. Before each identification, some set has not yet been reduced to a single vertex, so the current multigraph is connected and has at least $\ell + 2 \ge 3$ vertices. Hence, by Lemma~\ref{lm:identify}, no identification decreases the ratio of the number of spanning trees to the product of the vertex degrees. The final multigraph $H$ has vertices $p_0, p_1, \ldots, p_\ell$, where $p_{i - 1}$ and $p_i$ are joined by $c_i$ edges for each $i \in [\ell]$, and it has no other edges. Thus, $\tau(H) = \prod_{i = 1}^\ell c_i$ and $\deg_H(p_i) = c_i + c_{i + 1}$ for each $i \in \{0, 1, \ldots, \ell\}$, which proves \eqref{eq:cuts}.

Now, suppose that equality holds in \eqref{eq:cuts}, and let $x, y \in V_i$ be distinct for some $i \in \{0, 1, \ldots, \ell\}$. Then no identification changes the ratio of the number of spanning trees to the product of the vertex degrees. Since the final multigraph $H$ does not depend on the order of the identifications, we may identify $x$ and $y$ first, while the current multigraph is still $G$. Thus, Lemma~\ref{lm:identify} gives $N_G(x) = N_G(y)$, so $x$ and $y$ are not adjacent. Hence, for every $i \in \{0, 1, \ldots, \ell\}$, the set $V_i$ is independent and all the vertices of $V_i$ have the same neighborhood. Since $c_i \ge 1$ for every $i \in [\ell]$, it follows that $V_{i - 1}$ and $V_i$ are completely joined for every $i \in [\ell]$.

Conversely, suppose that the sets $V_0, V_1, \ldots, V_\ell$ are independent, and $V_{i - 1}$ and $V_i$ are completely joined for every $i \in [\ell]$. Then $G \cong \overline{\mathcal{K}}(n_0, n_1, \ldots, n_\ell)$, where $n_i \coloneqq |V_i|$ for $i \in \{0, 1, \ldots, \ell\}$. Let $n_i \coloneqq 0$ for $i \in \{-1, \ell + 1\}$. Since $c_i = n_{i - 1} n_i$ for every $i \in \{0, 1, \ldots, \ell + 1\}$, we have
\[
    \prod_{i = 0}^\ell (c_i + c_{i + 1}) = \prod_{i = 0}^\ell n_i (n_{i - 1} + n_{i + 1}) .
\]
Moreover, for every $i \in \{0, 1, \ldots, \ell\}$, all the vertices of $V_i$ have degree $n_{i - 1} + n_{i + 1}$, so $\pi(G) = \prod_{i = 0}^\ell (n_{i - 1} + n_{i + 1})^{n_i}$. Therefore, Lemma~\ref{lm:blowup} gives
\[
    \frac{\tau(G)}{\pi(G)} = \frac{\prod_{i = 1}^{\ell - 1} n_i}{\prod_{i = 0}^{\ell} (n_{i - 1} + n_{i + 1})} = \frac{\prod_{i = 1}^\ell n_{i - 1} n_i}{\prod_{i = 0}^{\ell} n_i (n_{i - 1} + n_{i + 1})} = \frac{\prod_{i = 1}^\ell c_i}{\prod_{i = 0}^\ell (c_i + c_{i + 1})} ,
\]
which shows that equality holds in \eqref{eq:cuts}.
\end{proof}

\noindent
We conclude this section with the following corollary of Lemma~\ref{lm:normalizedcuts}.

\begin{corollary}\label{cr:cuts}
Let $G$ be a connected graph, let $\ell \in \mathbb{N}$, and suppose that $V(G) = V_0 \sqcup V_1 \sqcup \cdots \sqcup V_\ell$, where the sets $V_0, V_1, \ldots, V_\ell$ are nonempty and each edge of $G$ lies within one of them or joins two consecutive ones. Then
\[
    \tau(G) \le \frac{\pi(G)}{2^{\ell - 1} \sqrt{e_G(V_0, V_1)\, e_G(V_{\ell - 1}, V_\ell)}} .
\]
\end{corollary}

\begin{proof}
For each $i \in [\ell]$, let $c_i \coloneqq e_G(V_{i - 1}, V_i)$, and let $c_i \coloneqq 0$ for $i \in \{0, \ell + 1\}$. The result follows from Lemma~\ref{lm:normalizedcuts}, since $c_0 + c_1 = c_1$, $c_\ell + c_{\ell + 1} = c_\ell$ and $c_i + c_{i + 1} \ge 2 \sqrt{c_i c_{i + 1}}$ for each $i \in [\ell - 1]$.
\end{proof}

\section{Diameters up to six}\label{sc:medium}

In this section, we prove Theorem~\ref{th:main} for diameters up to six. To this end, we need two propositions, which show that every nonbipartite triangle-free graph of diameter at most six has fewer spanning trees than a suitable bipartite graph of the same order and diameter. For any $n \ge 2$, recall that $K_{\lfloor \frac{n}{2} \rfloor, \lceil \frac{n}{2} \rceil} - e$ denotes the graph obtained from $K_{\lfloor \frac{n}{2} \rfloor, \lceil \frac{n}{2} \rceil}$ by deleting one edge. The first proposition treats diameters two and three. Although the case of diameter two follows from the observation of Xu, Dong and Xu~\cite{XuDongXu2026} discussed in the Introduction, we include it for completeness, since it requires no additional effort.

\begin{proposition}\label{th:23}
Let $G$ be a nonbipartite triangle-free graph of order $n \ge 6$. Then $\tau(G) < \tau(K_{\lfloor \frac{n}{2} \rfloor, \lceil \frac{n}{2} \rceil} - e)$.
\end{proposition}

\begin{proof}
We may assume that $G$ is connected, since otherwise $\tau(G) = 0$. Let $m \coloneqq |E(G)|$ and $\mu \coloneqq \lfloor \frac{(n - 1)^2}{4} \rfloor + 1$. By Lemma~\ref{lm:nbmantel}, $m \le \mu$. Hence, Lemma~\ref{lm:degprod} and the arithmetic--geometric mean inequality give
\[
    \tau(G) \le \frac{\pi(G)}{m} \le \frac{1}{m} \left( \frac{2m}{n} \right)^n = \left( \frac{2}{n} \right)^n m^{n - 1} \le \left( \frac{2}{n} \right)^n \mu^{n - 1} .
\]
Moreover, $K_{\lfloor \frac{n}{2} \rfloor, \lceil \frac{n}{2} \rceil} - e \cong \overline{\mathcal{K}}(1, \lfloor \frac{n}{2} \rfloor - 1, \lceil \frac{n}{2} \rceil - 1, 1)$. Since $\lfloor \frac{n}{2} \rfloor \lceil \frac{n}{2} \rceil = \lfloor \frac{n^2}{4} \rfloor$, Lemma~\ref{lm:blowup} gives
\[
    \tau(K_{\lfloor \frac{n}{2} \rfloor, \lceil \frac{n}{2} \rceil} - e) = \left( \left\lfloor \frac{n}{2} \right\rfloor - 1 \right) \left( \left\lceil \frac{n}{2} \right\rceil - 1 \right) \left\lfloor \frac{n}{2} \right\rfloor^{\lceil \frac{n}{2} \rceil - 2} \left\lceil \frac{n}{2} \right\rceil^{\lfloor \frac{n}{2} \rfloor - 2} = \frac{(\lfloor \frac{n}{2} \rfloor - 1) (\lceil \frac{n}{2} \rceil - 1) \lfloor \frac{n^2}{4} \rfloor^{n - 2}}{\lfloor \frac{n}{2} \rfloor^{\lfloor \frac{n}{2} \rfloor} \lceil \frac{n}{2} \rceil^{\lceil \frac{n}{2} \rceil}} .
\]
Therefore,
\begin{equation}\label{eq:23ratio}
    \frac{\tau(G)}{\tau(K_{\lfloor \frac{n}{2} \rfloor, \lceil \frac{n}{2} \rceil} - e)} \le \left( \frac{\mu}{\lfloor \frac{n^2}{4} \rfloor} \right)^{n - 1} \left( \frac{2}{n} \right)^n \left\lfloor \frac{n}{2} \right\rfloor^{\lfloor \frac{n}{2} \rfloor} \left\lceil \frac{n}{2} \right\rceil^{\lceil \frac{n}{2} \rceil} \frac{\lfloor \frac{n^2}{4} \rfloor}{(\lfloor \frac{n}{2} \rfloor - 1) (\lceil \frac{n}{2} \rceil - 1)} .
\end{equation}

We now bound the right-hand side of \eqref{eq:23ratio} in three parts. It is not difficult to verify that $\mu = \lfloor \frac{n^2}{4} \rfloor - \lfloor \frac{n}{2} \rfloor + 1$ and
\[
    (n - 1) \left( \left\lfloor \frac{n}{2} \right\rfloor - 1 \right) - \left\lfloor \frac{n^2}{4} \right\rfloor = \left( \left\lfloor \frac{n}{2} \right\rfloor - 1 \right)^2 - \left\lceil \frac{n}{2} \right\rceil \ge 0 .
\]
Thus, the inequality $e^x \ge 1 + x$, which holds for every $x \in \mathbb{R}$, gives
\begin{equation}\label{eq:23first}
    \left( \frac{\mu}{\lfloor \frac{n^2}{4} \rfloor} \right)^{n - 1} = \left( 1 - \frac{\lfloor \frac{n}{2} \rfloor - 1}{\lfloor \frac{n^2}{4} \rfloor} \right)^{n - 1} \le \exp\left( -\frac{(n - 1) (\lfloor \frac{n}{2} \rfloor - 1)}{\lfloor \frac{n^2}{4} \rfloor} \right) \le e^{-1} .
\end{equation}
Furthermore, since $\left( \frac{n}{2} \right)^2 \ge \lfloor \frac{n^2}{4} \rfloor$ and $n \ge 6$, we have
\begin{equation}\label{eq:23second}
    \left( \frac{2}{n} \right)^n \left\lfloor \frac{n}{2} \right\rfloor^{\lfloor \frac{n}{2} \rfloor} \left\lceil \frac{n}{2} \right\rceil^{\lceil \frac{n}{2} \rceil} \le \frac{\lfloor \frac{n}{2} \rfloor^{\lfloor \frac{n}{2} \rfloor} \lceil \frac{n}{2} \rceil^{\lceil \frac{n}{2} \rceil}}{\lfloor \frac{n^2}{4} \rfloor^{\frac{n}{2}}} = \left( \frac{\lceil \frac{n}{2} \rceil}{\lfloor \frac{n}{2} \rfloor} \right)^{\frac{1}{2} (\lceil \frac{n}{2} \rceil - \lfloor \frac{n}{2} \rfloor)} \le \sqrt{\frac{4}{3}} .
\end{equation}
Finally, $n \ge 6$ also implies
\begin{equation}\label{eq:23third}
    \frac{\lfloor \frac{n^2}{4} \rfloor}{(\lfloor \frac{n}{2} \rfloor - 1) (\lceil \frac{n}{2} \rceil - 1)} = \left( 1 + \frac{1}{\lfloor \frac{n}{2} \rfloor - 1} \right) \left( 1 + \frac{1}{\lceil \frac{n}{2} \rceil - 1} \right) \le \frac{9}{4} .
\end{equation}
Since $e > \frac{9}{2 \sqrt{3}}$, combining \eqref{eq:23ratio} with \eqref{eq:23first}--\eqref{eq:23third} yields $\tau(G) < \tau(K_{\lfloor \frac{n}{2} \rfloor, \lceil \frac{n}{2} \rceil} - e)$.
\end{proof}

\noindent
Proposition~\ref{th:23} now allows us to prove Theorem~\ref{th:main} for diameters two and three.

\begin{proof}[Proof of Theorem~\ref{th:main} for $d \in \{2, 3\}$]
For $d \in \{2, 3\}$ and $n \ge d + 1$, let $G \in \mathcal{G}_3(n, d)$ be nonbipartite. Since $G$ contains an odd cycle of length at least five, we have $n \ge 5$. If $n = 5$, then $G \cong C_5$, so $d = 2$ and $\tau(G) = 5 < 12 = \tau(K_{2, 3})$, where $K_{2, 3} \in \mathcal{B}(5, 2)$. If $n \ge 6$, then Proposition~\ref{th:23} gives $\tau(G) < \tau(K_{\lfloor \frac{n}{2} \rfloor, \lceil \frac{n}{2} \rceil} - e) < \tau(K_{\lfloor \frac{n}{2} \rfloor, \lceil \frac{n}{2} \rceil})$, where $K_{\lfloor \frac{n}{2} \rfloor, \lceil \frac{n}{2} \rceil} \in \mathcal{B}(n, 2)$ and $K_{\lfloor \frac{n}{2} \rfloor, \lceil \frac{n}{2} \rceil} - e \in \mathcal{B}(n, 3)$. In both cases, $G$ does not maximize the number of spanning trees over $\mathcal{G}_3(n, d)$.
\end{proof}

To treat diameters four, five and six, we prove that every nonbipartite triangle-free graph of diameter at most six and excess $w \in \mathbb{N}_0$ has fewer spanning trees than $F_w$. Although $F_w$ has diameter four, attaching a suitable path to it yields, for any $d \ge 4$, a bipartite graph of diameter $d$ and excess $w$ with $\tau(F_w)$ spanning trees. We first bound the number of edges of a connected nonbipartite triangle-free graph in terms of its diameter and excess.

\begin{lemma}\label{lm:folding}
Let $G$ be a connected nonbipartite triangle-free graph of diameter $d \ge 2$ and excess $w \in \mathbb{N}_0$. Then $|E(G)| \le d - 3 + \lfloor \frac{(w + 3)^2}{4} \rfloor$.
\end{lemma}

\begin{proof}
Since $G$ is nonbipartite, we have $w \ge 1$. Let $P = v_0 v_1 \cdots v_d$ be a diametral path of $G$, and let $x \in V(G) \setminus V(P)$. Suppose that the neighbors of $x$ on $P$ are $v_{i_1}, v_{i_2}, \ldots, v_{i_\ell}$ for some $\ell \in \mathbb{N}_0$. Any two distinct indices among $i_1, i_2, \ldots, i_\ell$ differ by at least two, since $G$ is triangle-free, and by at most two, since otherwise $P$ would not be a shortest path between $v_0$ and $v_d$. Thus, $x$ either has at most one neighbor on $P$, or has precisely two neighbors $v_{i_1}$ and $v_{i_2}$ on $P$ such that $|i_1 - i_2| = 2$.

Let $H$ be the graph obtained from $G - V(P)$ by adding four new vertices $c_0, c_1, c_2, c_3$ that form the cycle $C \coloneqq c_0 c_1 c_2 c_3 c_0$, and by joining each vertex $x \in V(G) \setminus V(P)$ to $c_{i \bmod 4}$ for every neighbor $v_i$ of $x$ on $P$. If $x$ has two neighbors on $P$ in $G$, then their indices differ by two, so $x$ is joined to two antipodal vertices of $C$ in $H$. Moreover, $P$ is an induced subgraph of $G$, since it is a shortest path. Therefore, $H$ has $w + 4$ vertices and $|E(G)| - d + 4$ edges.

The mapping that sends $v_i$ to $c_{i \bmod 4}$ for each $i \in \{0, 1, \ldots, d\}$ and fixes each vertex of $V(G) \setminus V(P)$ is a homomorphism from $G$ to $H$. Hence, $H$ is nonbipartite because $G$ is nonbipartite. Now, observe that $G - V(P)$ and $C$ are both triangle-free, while if a vertex from $V(G) \setminus V(P)$ has two neighbors on $C$ in $H$, then they are nonadjacent. Therefore, if $H$ contained a triangle, then this triangle would contain exactly one vertex of $C$. In this case, there would exist vertices $x, y \in V(G) \setminus V(P)$ and indices $i, j \in \{0, 1, \ldots, d\}$ such that $i \le j$, $i \equiv j \pmod 4$ and $x y, x v_i, y v_j \in E(G)$. If $i \neq j$, then $v_0 \cdots v_i x y v_j \cdots v_d$ would be a shorter path between $v_0$ and $v_d$ than $P$, which is impossible. On the other hand, if $i = j$, then $G$ would contain the triangle $v_i x y v_i$, which is also impossible. Thus, $H$ is a nonbipartite triangle-free graph of order $w + 4$, so Lemma~\ref{lm:nbmantel} gives $|E(G)| - d + 4 \le \lfloor \frac{(w + 3)^2}{4} \rfloor + 1$, as desired.
\end{proof}

\noindent
We also need the following technical lemma, which gives another lower bound on $\tau(F_w)$.

\begin{lemma}\label{lm:midcompare}
For every $w \in \mathbb{N}_0$, we have
\[
    \tau(F_w) > \frac{1}{\max\{32, \lfloor \frac{(w + 3)^2}{4} \rfloor + 3\}} \left( \frac{(w + 3)(w + 4) + 4}{2(w + 5)} \right)^{w + 5} .
\]
\end{lemma}

\begin{proof}
By Lemma~\ref{lm:Dw}, it suffices to prove that
\begin{equation}\label{eq:midsuff}
    \frac{w + 1}{8} \left( \frac{w + 4}{2} \right)^{w + 2} > \frac{1}{\max\{32, \lfloor \frac{(w + 3)^2}{4} \rfloor + 3\}} \left( \frac{(w + 3)(w + 4) + 4}{2(w + 5)} \right)^{w + 5} .
\end{equation}
For $0 \le w \le 19$, the following \texttt{SageMath} \cite{SageMath} script verifies that the left-hand side of \eqref{eq:midsuff} exceeds the right-hand side by more than $\frac{1}{10}$.
\begin{lstlisting}
for w in range(20):
    left = (w + 1) / 8 * ((w + 4) / 2) ** (w + 2)
    right = (((w + 3) * (w + 4) + 4) / (2 * (w + 5))) ** (w + 5)
    right /= max(32, floor((w + 3) ** 2 / 4) + 3)
    print(left - right > 1 / 10)
\end{lstlisting}

Now, let $w \ge 20$. Observe that
\begin{equation}\label{eq:midmax}
    \max\left\{32, \left\lfloor \frac{(w + 3)^2}{4} \right\rfloor + 3\right\} \ge \frac{(w + 3)^2 - 1}{4} + 3 = \frac{w^2 + 6w + 20}{4} .
\end{equation}
Moreover, $(w + 3)(w + 4) + 4 = (w + 4)(w + 5) - 2(w + 2)$, so the inequality $e^x \ge 1 + x$, which holds for every $x \in \mathbb{R}$, gives
\begin{align}
    \left( \frac{(w + 3)(w + 4) + 4}{2(w + 5)} \right)^{w + 5} &= \left( \frac{w + 4}{2} \right)^{w + 5} \left( 1 - \frac{2(w + 2)}{(w + 4)(w + 5)} \right)^{w + 5} \notag\\
    &\le \left( \frac{w + 4}{2} \right)^{w + 5} \exp\left( -2 + \frac{4}{w + 4} \right) . \label{eq:midbase}
\end{align}
Since $w \ge 20$, we also have $\exp(-2 + \frac{4}{w + 4}) \le e^{-\frac{11}{6}}$. By combining this with \eqref{eq:midmax} and \eqref{eq:midbase}, we conclude that
\[
    \frac{1}{\max\{32, \lfloor \frac{(w + 3)^2}{4} \rfloor + 3\}} \left( \frac{(w + 3)(w + 4) + 4}{2(w + 5)} \right)^{w + 5} \le \frac{4}{w^2 + 6w + 20} \left( \frac{w + 4}{2} \right)^{w + 5} e^{-\frac{11}{6}} ,
\]
so it suffices to prove that
\[
    \frac{w + 1}{8} \left( \frac{w + 4}{2} \right)^{w + 2} > \frac{4}{w^2 + 6w + 20} \left( \frac{w + 4}{2} \right)^{w + 5} e^{-\frac{11}{6}} ,
\]
which is equivalent to
\begin{equation}\label{eq:midpoly}
    e^{\frac{11}{6}} (w + 1)(w^2 + 6w + 20) > 4 (w + 4)^3 .
\end{equation}
Since $e^{\frac{11}{6}} > 5$, the inequality \eqref{eq:midpoly} follows from
\begin{align*}
    5 (w + 1)(w^2 + 6w + 20) - 4 (w + 4)^3 &= w \big( w (w - 13) - 62 \big) - 156\\
    &\ge 20 (20 \cdot 7 - 62) - 156 = 1404 > 0 . \qedhere
\end{align*}
\end{proof}

\noindent
We can now prove the second proposition, which treats diameters four, five and six.

\begin{proposition}\label{th:medium}
Let $G$ be a connected nonbipartite triangle-free graph of diameter at most six and excess $w \in \mathbb{N}_0$. Then $\tau(G) < \tau(F_w)$.
\end{proposition}

\begin{proof}
Attaching a path of length $6 - \diam(G)$ to an endpoint of a diametral path of $G$ yields a nonbipartite triangle-free graph $H$ such that $\diam(H) = 6$, $w(H) = w(G)$ and $\tau(H) = \tau(G)$. Thus, we may assume without loss of generality that $\diam(G) = 6$, in which case $G$ has $w + 7$ vertices.

Let $v_0 v_1 \cdots v_6$ be a diametral path of $G$, and let $A_1 \coloneqq N_G(v_0) \setminus \{v_1\}$, $A_2 \coloneqq N_G(v_1) \setminus \{v_0\}$, $B_1 \coloneqq N_G(v_5)$ and $B_2 \coloneqq N_G(v_6)$. Since $G$ is triangle-free, these four sets are independent, and $A_1 \cap A_2 = B_1 \cap B_2 = \varnothing$. Moreover, each vertex of $A_1 \cup A_2$ is at distance at most two from $v_0$, while each vertex of $B_1 \cup B_2$ is at distance at most two from $v_6$. Since $\dist_G(v_0, v_6) = 6$, it follows that the sets $A_1, A_2, B_1, B_2$ are pairwise disjoint and that none of them contains $v_0$, $v_1$ or $v_3$. Furthermore, $\dist_G(v_0, v_5) = \dist_G(v_1, v_6) = 5$, so $\dist_G(x, y) \ge 3$ for all $i \in [2]$, $x \in A_i$ and $y \in B_i$.

Let $m \coloneqq |E(G)|$, and let $H$ be the graph obtained from $G - v_0 - v_1$ by adding all the edges between $A_i$ and $B_i$ for each $i \in [2]$. The graph $G - v_0 - v_1$ is triangle-free and contains the pairwise disjoint independent sets $A_1, A_2, B_1, B_2$, since none of them contains $v_0$ or $v_1$. Moreover, deleting vertices does not decrease distances, so $\dist_{G - v_0 - v_1}(x, y) \ge 3$ for all $i \in [2]$, $x \in A_i$ and $y \in B_i$. Thus, Lemma~\ref{lm:disjointjoins} implies that $H$ is triangle-free. None of the added edges belongs to $G$, so
\begin{equation}\label{eq:edgesH}
    |E(H)| = m - \deg_G(v_0) - \deg_G(v_1) + 1 + (\deg_G(v_0) - 1) \deg_G(v_5) + (\deg_G(v_1) - 1) \deg_G(v_6) .
\end{equation}

The mapping that sends $v_0$ to $v_6$ and $v_1$ to $v_5$ and fixes each vertex of $V(G) \setminus \{v_0, v_1\}$ is a homomorphism from $G$ to $H$, since $v_6 \in B_1$ and $v_5 \in B_2$. Hence, $H$ is nonbipartite because $G$ is nonbipartite. Moreover, $N_H(v_3) = N_G(v_3)$ and $N_H(v_6) = N_G(v_6) \cup A_1$, while no vertex of $N_G(v_3)$ lies in $N_G(v_0) \cup N_G(v_6)$. Thus, adding the edge $v_3 v_6$ to $H$ yields a nonbipartite triangle-free graph of order $w + 5$, so Lemma~\ref{lm:nbmantel} gives
\begin{equation}\label{eq:Hbound}
    |E(H)| \le \left\lfloor \frac{(w + 4)^2}{4} \right\rfloor .
\end{equation}

Next, we consider the sequence of $w + 5$ positive integers obtained from the sequence of vertex degrees of $G$ by replacing $\deg_G(v_0)$, $\deg_G(v_1)$, $\deg_G(v_5)$ and $\deg_G(v_6)$ with the two new entries $\deg_G(v_0) \deg_G(v_5)$ and $\deg_G(v_1) \deg_G(v_6)$. The product of the entries of the new sequence is also $\pi(G)$, while by \eqref{eq:edgesH} and \eqref{eq:Hbound}, their sum is $|E(H)| + m - 1 \le \lfloor \frac{(w + 4)^2}{4} \rfloor + m - 1$. By applying Corollary~\ref{cr:cuts} to the distance layers of $G$ from $v_0$, we get $\tau(G) \le \frac{\pi(G)}{32}$. Together with Lemma~\ref{lm:degprod}, this yields $\tau(G) \le \frac{\pi(G)}{\max\{32, m\}}$, so the arithmetic--geometric mean inequality gives
\begin{equation}\label{eq:medtau}
    \tau(G) \le \frac{1}{\max\{32, m\}} \left( \frac{\lfloor \frac{(w + 4)^2}{4} \rfloor + m - 1}{w + 5} \right)^{w + 5} .
\end{equation}

Since $G$ contains a cycle, we have $m \ge w + 7$, while Lemma~\ref{lm:folding} gives $m \le \lfloor \frac{(w + 3)^2}{4} \rfloor + 3$. Let $f, g \colon [w + 7, +\infty) \to \mathbb{R}$ be given by
\[
    f(x) \coloneqq \frac{1}{32} \left( \frac{\lfloor \frac{(w + 4)^2}{4} \rfloor + x - 1}{w + 5} \right)^{w + 5} \qquad \text{and} \qquad g(x) \coloneqq \frac{1}{x} \left( \frac{\lfloor \frac{(w + 4)^2}{4} \rfloor + x - 1}{w + 5} \right)^{w + 5} ,
\]
so that the right-hand side of \eqref{eq:medtau} equals $\min\{f(m), g(m)\}$. The function $f$ is clearly increasing. The function $g$ is also increasing, since for every $x \in (w + 7, +\infty)$, the derivative $g'(x)$ has the same sign as
\[
    (w + 4) x - \left\lfloor \frac{(w + 4)^2}{4} \right\rfloor + 1 > (w + 4)(w + 7) - \frac{(w + 4)^2}{4} + 1 > 0 .
\]
Therefore, $\tau(G) \le \min\{f(\lfloor \frac{(w + 3)^2}{4} \rfloor + 3), g(\lfloor \frac{(w + 3)^2}{4} \rfloor + 3)\}$. Moreover, it is not difficult to verify that $\lfloor \frac{(w + 4)^2}{4} \rfloor + \lfloor \frac{(w + 3)^2}{4} \rfloor = \frac{(w + 3)(w + 4)}{2}$, so
\[
    \tau(G) \le \frac{1}{\max\{32, \lfloor \frac{(w + 3)^2}{4} \rfloor + 3\}} \left( \frac{(w + 3)(w + 4) + 4}{2(w + 5)} \right)^{w + 5} ,
\]
and Lemma~\ref{lm:midcompare} gives $\tau(G) < \tau(F_w)$.
\end{proof}

\noindent
Proposition~\ref{th:medium} now allows us to prove Theorem~\ref{th:main} for diameters four, five and six.

\begin{proof}[Proof of Theorem~\ref{th:main} for $d \in \{4, 5, 6\}$]
For $d \in \{4, 5, 6\}$ and $n \ge d + 1$, let $G \in \mathcal{G}_3(n, d)$ be nonbipartite and let $w \coloneqq n - d - 1$. Attaching a path of length $d - 4$ to a vertex of $F_w$ of eccentricity four yields a graph in $\mathcal{B}(n, d)$ with $\tau(F_w)$ spanning trees. By Proposition~\ref{th:medium}, $\tau(G) < \tau(F_w)$, so $G$ does not maximize the number of spanning trees over $\mathcal{G}_3(n, d)$.
\end{proof}

\section{Diameters at least seven}\label{sc:large}

In the present section, we prove Theorem~\ref{th:main} for diameters at least seven. To this end, we first reduce the problem to 2-connected graphs, and then show that every 2-connected triangle-free graph of diameter at least seven and excess $w \in \mathbb{N}_0$ has fewer spanning trees than $F_w$.

\subsection{Reduction to 2-connected graphs}

We begin with a simple lemma on the identification of two vertices from vertex-disjoint graphs.

\begin{lemma}\label{lm:glue}
Let $G_1$ and $G_2$ be vertex-disjoint connected graphs, each with at least two vertices, let $v_1 \in V(G_1)$ and $v_2 \in V(G_2)$, and let $G$ be the graph obtained by identifying $v_1$ and $v_2$. Then $\tau(G) = \tau(G_1) \tau(G_2)$ and $w(G_1) + w(G_2) \le w(G)$. Moreover, $w(G_1) + w(G_2) = w(G)$ if and only if $\ecc_{G_i}(v_i) = \diam(G_i)$ for each $i \in [2]$.
\end{lemma}

\begin{proof}
Let $v$ denote the vertex of $G$ obtained by identifying $v_1$ and $v_2$. By renaming $v_1$ and $v_2$ to $v$, we regard $G_1$ and $G_2$ as induced subgraphs of $G$ whose only common vertex is $v$. Observe that every path between a vertex of $G_1$ and a vertex of $G_2$ passes through $v$. Hence, the spanning trees of $G$ are precisely the unions of a spanning tree of $G_1$ and a spanning tree of~$G_2$, so $\tau(G) = \tau(G_1) \tau(G_2)$.

For all $i \in [2]$ and $x, y \in V(G_i)$, we have $\dist_G(x, y) = \dist_{G_i}(x, y)$, while $\dist_G(x, y) = \dist_{G_1}(x, v) + \dist_{G_2}(v, y)$ for all $x \in V(G_1)$ and $y \in V(G_2)$. Thus,
\[
    \diam(G) = \max\{\diam(G_1), \diam(G_2), \ecc_{G_1}(v) + \ecc_{G_2}(v)\}.
\]
Since $\diam(G_1), \diam(G_2) \ge 1$, this implies $\diam(G) \le \diam(G_1) + \diam(G_2)$, with equality if and only if $\ecc_{G_i}(v) = \diam(G_i)$ for each $i \in [2]$. Moreover, $|V(G)| = |V(G_1)| + |V(G_2)| - 1$, so
\begin{align*}
    w(G) &= |V(G)| - \diam(G) - 1\\
    &\ge \big( |V(G_1)| - \diam(G_1) - 1 \big) + \big( |V(G_2)| - \diam(G_2) - 1 \big)\\
    &= w(G_1) + w(G_2) ,
\end{align*}
with equality if and only if $\diam(G) = \diam(G_1) + \diam(G_2)$.
\end{proof}

Next, for each $w \in \mathbb{N}_0$, recall that $F_w = \overline{\mathcal{K}}(1, \lfloor \frac{w + 1}{4} \rfloor + 1, \lfloor \frac{w}{2} \rfloor + 1, \lceil \frac{w}{4} \rceil + 1, 1)$, and let
\[
    \beta(w) \coloneqq \begin{cases}
        \tau\big(\overline{\mathcal{K}}(1, 2, 5, 5, 2, 1)\big), & \text{if $w = 10$},\\
        \tau(F_w), & \text{otherwise} .
    \end{cases}
\]
The following lemma shows that $\beta(w)$ is the maximum number of spanning trees of a connected bipartite graph of excess $w$.

\begin{lemma}\label{lm:beta}
Let $w \in \mathbb{N}_0$. Then $\beta(w)$ is the maximum number of spanning trees over all the connected bipartite graphs of excess $w$.
\end{lemma}

\begin{proof}
Note that $\beta(w)$ is the number of spanning trees of a connected bipartite graph of excess~$w$, namely, of $\overline{\mathcal{K}}(1, 2, 5, 5, 2, 1)$ if $w = 10$, and of $F_w$ otherwise. Thus, it suffices to show that every connected bipartite graph $G$ of excess $w$ satisfies $\tau(G) \le \beta(w)$. By Table~\ref{tab:bipartite} and Lemma~\ref{lm:blowup}, $\beta(w)$ is the maximum number of spanning trees over $\mathcal{B}(d + 1 + w, d)$ for every $d \ge 5$. If $\diam(G) \ge 5$, then $G \in \mathcal{B}(\diam(G) + 1 + w, \diam(G))$, so $\tau(G) \le \beta(w)$. Otherwise, attaching a path of length $5 - \diam(G)$ to an endpoint of a diametral path of $G$ yields a graph in $\mathcal{B}(w + 6, 5)$ with $\tau(G)$ spanning trees, so again $\tau(G) \le \beta(w)$.
\end{proof}

\noindent
We now show that $\beta$ is supermultiplicative and increasing.

\begin{lemma}\label{lm:betaprops}
For any $w_1, w_2 \in \mathbb{N}_0$, we have $\beta(w_1) \beta(w_2) \le \beta(w_1 + w_2)$. In particular, $\beta$ is increasing.
\end{lemma}

\begin{proof}
By the definition of $\beta$, there exist vertex-disjoint connected bipartite graphs $G_1$ and $G_2$, each with at least five vertices, such that $w(G_i) = w_i$ and $\tau(G_i) = \beta(w_i)$ for each $i \in [2]$. Let $v_1 \in V(G_1)$ and $v_2 \in V(G_2)$ be vertices of eccentricity $\diam(G_1)$ and $\diam(G_2)$, respectively, and let $G$ be the graph obtained by identifying $v_1$ and $v_2$. Then $G$ is connected and bipartite, and Lemma~\ref{lm:glue} gives $w(G) = w_1 + w_2$ and $\tau(G) = \beta(w_1) \beta(w_2)$. Thus, Lemma~\ref{lm:beta} yields $\beta(w_1) \beta(w_2) \le \beta(w_1 + w_2)$. Since $\beta(1) = 4$, it follows that $\beta(w + 1) \ge 4 \beta(w) > \beta(w)$ for each $w \in \mathbb{N}_0$.
\end{proof}

\noindent
In the following lemma, we reduce the remaining case of Theorem~\ref{th:main} to 2-connected graphs.

\begin{lemma}\label{lm:reduction}
Suppose that every 2-connected nonbipartite triangle-free graph $H$ satisfies $\tau(H) < \beta(w(H))$. Then every connected nonbipartite triangle-free graph $G$ satisfies $\tau(G) < \beta(w(G))$.
\end{lemma}

\begin{proof}
We carry out the proof by induction on the order of $G$. If $G$ is 2-connected, then the claim holds by assumption. Otherwise, since $G$ is nonbipartite, its order is at least three, so it has a cut vertex $v$. Let $U$ be the vertex set of a component of $G - v$, and let $G_1 \coloneqq G[U \cup \{v\}]$ and $G_2 \coloneqq G[V(G) \setminus U]$. Then $G_1$ and $G_2$ are connected triangle-free graphs with fewer vertices than~$G$, each with at least two vertices, whose only common vertex is $v$. Every cycle of $G$ lies in $G_1$ or in $G_2$, so at least one of $G_1$ and $G_2$ is nonbipartite. For each $i \in [2]$, if $G_i$ is nonbipartite, then $\tau(G_i) < \beta(w(G_i))$ by the induction hypothesis, and otherwise, $\tau(G_i) \le \beta(w(G_i))$ by Lemma~\ref{lm:beta}. Thus, Lemmas~\ref{lm:glue} and~\ref{lm:betaprops} give
\[
    \tau(G) = \tau(G_1) \tau(G_2) < \beta(w(G_1))\, \beta(w(G_2)) \le \beta(w(G_1) + w(G_2)) \le \beta(w(G)) . \qedhere
\]
\end{proof}

Our next goal is to verify the assumption of Lemma~\ref{lm:reduction}, namely, to show that every 2-connected nonbipartite triangle-free graph $G$ satisfies $\tau(G) < \beta(w(G))$. By Proposition~\ref{th:medium} and Lemma~\ref{lm:beta}, this holds whenever $\diam(G) \le 6$.

\subsection{2-connected graphs of diameter at least seven}

In this subsection, we prove that every 2-connected triangle-free graph $G$ of diameter at least seven has fewer spanning trees than $F_{w(G)}$. We start with an auxiliary lemma on triangle-free graphs.

\begin{lemma}\label{lm:distantpairs}
Let $G$ be a triangle-free graph of order $n \in \mathbb{N}_0$, and suppose that there are exactly $k$ unordered pairs of distinct vertices of $G$ at distance at least three. Then $2|E(G)| + k \le \frac{n^2}{2}$.
\end{lemma}

\begin{proof}
We carry out the proof by induction on $n$. For $n \in \{0, 1\}$, the statement trivially holds, so we assume that $n \ge 2$. For a graph $H$ and distinct vertices $x, y \in V(H)$, we define the weight of the pair $\{x, y\}$ in $H$ to be two if $x$ and $y$ are adjacent, zero if $\dist_H(x, y) = 2$, and one if $\dist_H(x, y) \ge 3$. Then $2|E(G)| + k$ is the total weight of all the pairs of distinct vertices of $G$ in~$G$.

If $G$ has no edges, then every pair of distinct vertices of $G$ has weight one, so $2|E(G)| + k = \binom{n}{2} \le \frac{n^2}{2}$. Now, suppose that $G$ has an edge $uv$, and let $G' \coloneqq G - u - v$. In this case, the pair $\{u, v\}$ has weight two in $G$. Let $x \in V(G) \setminus \{u, v\}$. If $x$ is adjacent to one of $u$ and $v$, then it is not adjacent to the other one, since $G$ is triangle-free, so the pairs $\{x, u\}$ and $\{x, v\}$ have weights two and zero in $G$, in some order. Otherwise, each of these two pairs has weight at most one in~$G$. Hence, the pairs that contain $u$ or $v$ have total weight at most $2 + 2(n - 2) = 2(n - 1)$ in~$G$. Moreover, deleting vertices does not decrease distances, so the weight of each pair of distinct vertices of $G'$ in $G$ is at most its weight in $G'$. By the induction hypothesis, the total weight of these pairs in $G'$ is at most $\frac{(n - 2)^2}{2}$. Therefore,
\[
    2|E(G)| + k \le 2(n - 1) + \frac{(n - 2)^2}{2} = \frac{n^2}{2} . \qedhere
\]
\end{proof}

\noindent
Next, we consider the distance layers of 2-connected graphs.

\begin{lemma}\label{lm:layers}
Let $G$ be a 2-connected graph, let $v \in V(G)$ be a vertex of eccentricity $\ell \ge 2$, and let $V_0, V_1, \ldots, V_\ell$ be the distance layers of $G$ from $v$. Then $|V_i| \ge 2$ for each $i \in [\ell - 1]$ and $e_G(V_{i - 1}, V_i) \ge 2$ for each $i \in [\ell]$. Consequently, $|V(G)| \ge 2\ell$.
\end{lemma}

\begin{proof}
If $|V_i| = 1$ for some $i \in [\ell - 1]$, then the unique vertex of $V_i$ is a cut vertex, which contradicts the 2-connectedness of $G$. Thus, $|V_i| \ge 2$ for each $i \in [\ell - 1]$, which immediately implies $|V(G)| \ge 2\ell$. Moreover, for each $i \in [\ell - 1]$, every vertex of $V_i$ has a neighbor in $V_{i - 1}$, hence $e_G(V_{i - 1}, V_i) \ge |V_i| \ge 2$. Finally, every vertex of $V_\ell$ has a neighbor in $V_{\ell - 1}$, so $e_G(V_{\ell - 1}, V_\ell) \ge 1$. If equality held, then the unique edge between $V_{\ell - 1}$ and $V_\ell$ would be a cut edge. Since $G$ is 2-connected, it has no cut edge, so $e_G(V_{\ell - 1}, V_\ell) \ge 2$.
\end{proof}

Together with Corollary~\ref{cr:cuts}, Lemma~\ref{lm:layers} yields the following upper bound on the number of spanning trees.

\begin{corollary}\label{cr:twoconn}
Let $G$ be a 2-connected graph of diameter $d \ge 2$. Then $\tau(G) \le 2^{-d} \pi(G)$.
\end{corollary}

\begin{proof}
Let $V_0, V_1, \ldots, V_d$ be the distance layers of $G$ from an endpoint of a diametral path of~$G$. Then Lemma~\ref{lm:layers} gives $e_G(V_0, V_1) \ge 2$ and $e_G(V_{d - 1}, V_d) \ge 2$, so the result follows from Corollary~\ref{cr:cuts}.
\end{proof}

We now proceed with the following technical lemma on the product of the vertex degrees of 2-connected triangle-free graphs of diameter at least seven.

\begin{lemma}\label{lm:pairbound}
Let $G$ be a 2-connected triangle-free graph of diameter $d \ge 7$ and excess $w \in \mathbb{N}_0$.
\begin{enumerate}[label=\textbf{(\roman*)}]
\item If $d = 7$, then $w \ge 6$,
\[
    \pi(G) \le 36 \left( \frac{w^2 + 4w + 16}{2(w + 4)} \right)^{w + 4} \qquad \text{and} \qquad \tau(G) \le \frac{72}{w} \left( \frac{w^2 + 4w + 16}{2(w + 3)} \right)^{w + 3} .
\]
\item If $d \ge 8$, then
\[
    \pi(G) \le 4^{d - 2} \left( \frac{w^2 - 2w(d - 9) + (d^2 - 10d + 17)}{2(w + 3)} \right)^{w + 3} .
\]
\end{enumerate}
\end{lemma}

\begin{proof}
Let $p_0 p_1 \cdots p_d$ be a diametral path of $G$, and let $V_0, V_1, \ldots, V_d$ be the distance layers of $G$ from $p_0$. By Lemma~\ref{lm:layers}, each of the sets $V_1, V_2, \ldots, V_{d - 1}$ has at least two vertices. For each $i \in [d]$ and $x \in V_i$, we choose a neighbor of $x$ in $V_{i - 1}$, which we call the parent of $x$, in such a way that $p_{i - 1}$ is the parent of $p_i$. Let $q_{d - 1}$ be an arbitrary vertex of $V_{d - 1} \setminus \{p_{d - 1}\}$. For $i = d - 2, d - 3, \ldots, 1$, in this order, we let $q_i$ be the parent of $q_{i + 1}$ if it differs from $p_i$, and an arbitrary vertex of $V_i \setminus \{p_i\}$ otherwise. Moreover, let $S_0 \coloneqq \{p_0\}$, $S_d \coloneqq \{p_d\}$ and $S_i \coloneqq \{p_i, q_i\}$ for each $i \in [d - 1]$, so that the parents of all the vertices of $S_i$ lie in $S_{i - 1}$ for each $i \in [d]$. We also let $S_i \coloneqq \varnothing$ for $i \in \{ -1, d + 1 \}$, $S \coloneqq S_0 \sqcup S_1 \sqcup \cdots \sqcup S_d$ and $R \coloneqq V(G) \setminus S$. Then $|S| = 2d$ and $|R| = w - d + 1$. Finally, for each $x \in S$, let $a_x \coloneqq |N_G(x) \cap R|$, so that $\deg_G(x) = |N_G(x) \cap S| + a_x$. For an illustration of these definitions, see Figure~\ref{fig:selectedsets}.

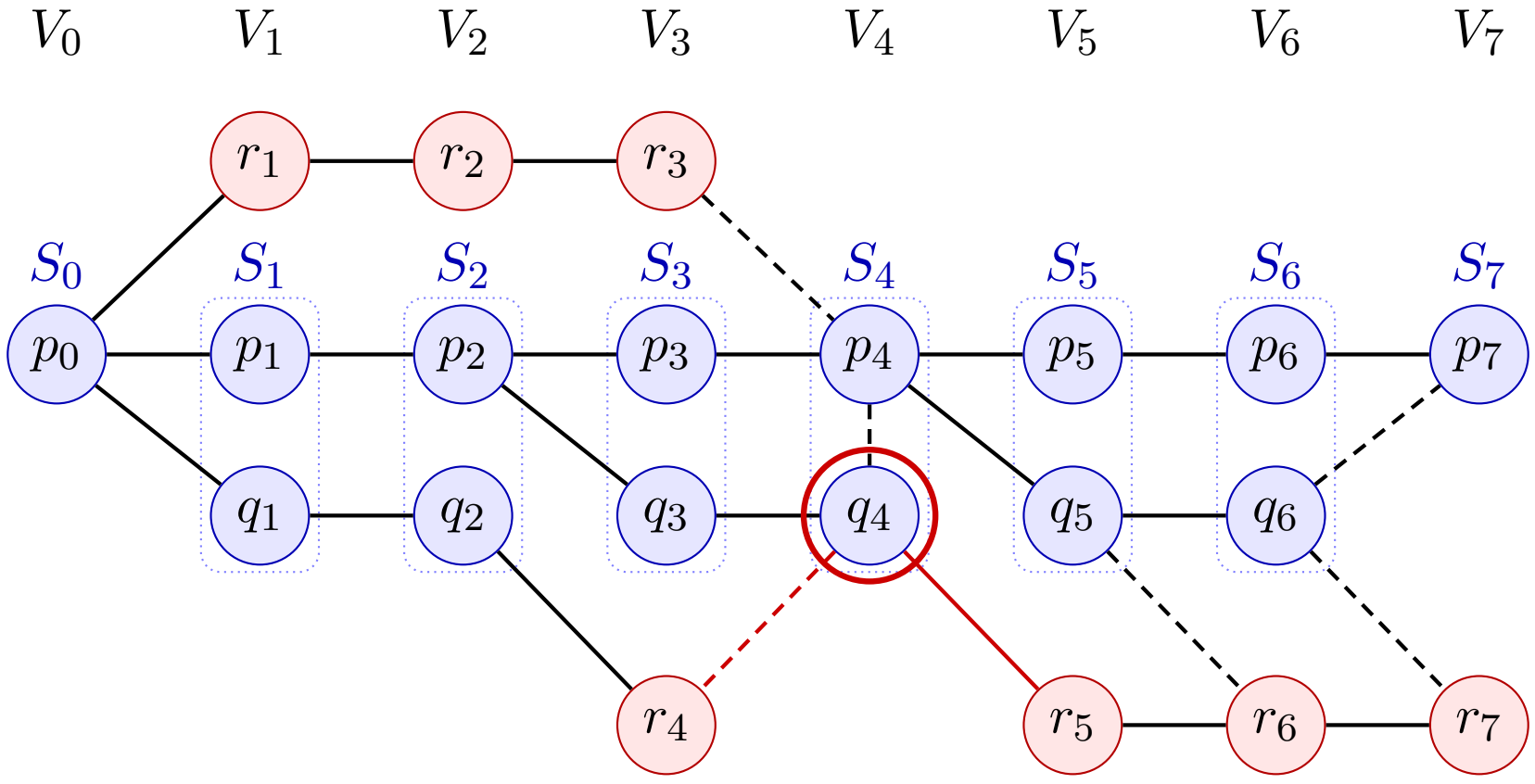
\begin{figure}[ht]
\centering
\begin{tikzpicture}[
    x=1.45cm,y=1.15cm,
    vertex/.style={circle,draw=blue!70!black,
        fill=blue!10,minimum size=7mm,inner sep=1pt},
    residual/.style={circle,draw=red!70!black,
        fill=red!10,minimum size=7mm,inner sep=1pt},
    parent/.style={thick},
    extra/.style={thick,densely dashed},
    marked/.style={red!80!black}
]

\foreach \i in {0,...,7}{
    \node at (\i,2) {$V_{\i}$};
    \node[blue!70!black] at (\i,0.55) {$S_{\i}$};
}
\foreach \i in {1,...,6}{
    \draw[blue!50,densely dotted,rounded corners]
        (\i-0.29,0.35) rectangle (\i+0.29,-1.35);
}

\foreach \i in {0,...,7}{
    \node[vertex] (p\i) at (\i,0) {$p_{\i}$};
}
\foreach \i in {1,...,6}{
    \node[vertex] (q\i) at (\i,-1) {$q_{\i}$};
}

\node[residual] (r1) at (1,1.2) {$r_1$};
\node[residual] (r2) at (2,1.2) {$r_2$};
\node[residual] (r3) at (3,1.2) {$r_3$};
\node[residual] (r4) at (3,-2.3) {$r_4$};
\node[residual] (r5) at (5,-2.3) {$r_5$};
\node[residual] (r6) at (6,-2.3) {$r_6$};
\node[residual] (r7) at (7,-2.3) {$r_7$};

\foreach \i in {0,...,6}{
    \pgfmathtruncatemacro{\next}{\i+1}
    \draw[parent] (p\i) -- (p\next);
}
\draw[parent] (p0) -- (q1);
\draw[parent] (q1) -- (q2);
\draw[parent] (p2) -- (q3);
\draw[parent] (q3) -- (q4);
\draw[parent] (p4) -- (q5);
\draw[parent] (q5) -- (q6);
\draw[parent] (p0) -- (r1);
\draw[parent] (r1) -- (r2);
\draw[parent] (r2) -- (r3);
\draw[parent] (q2) -- (r4);
\draw[parent,marked] (q4) -- (r5);
\draw[parent] (r5) -- (r6);
\draw[parent] (r6) -- (r7);

\draw[extra] (p4) -- (q4);
\draw[extra] (q6) -- (p7);
\draw[extra] (r3) -- (p4);
\draw[extra,marked] (q4) -- (r4);
\draw[extra] (q5) -- (r6);
\draw[extra] (q6) -- (r7);

\draw[red!80!black,very thick] (q4) circle[radius=4.7mm];

\end{tikzpicture}
\caption{The sets $S_0, S_1, \ldots, S_7$ and $R = \{r_1, r_2, \ldots, r_7\}$ for a 2-connected triangle-free graph of diameter seven. The solid edges join vertices with their parents, while the dashed edges are the remaining edges. The vertex $q_4$ is circled in red, and its two edges towards $R$ are also drawn in red, showing that $a_{q_4} = 2$.}
\label{fig:selectedsets}
\end{figure}

Let $i \in \{0, 1, \ldots, d\}$ and $x \in V_i$. Since $G$ is triangle-free, the neighbors of $x$ in $S$ form an independent set, and all of them lie in $S_{i - 1} \cup S_i \cup S_{i + 1}$. If $i \in [d - 1]$, then $S_{i - 1} \cup S_i \cup S_{i + 1}$ contains the edge between $q_i$ and its parent and the edge $p_i p_{i + 1}$, which have no common endpoint, so at least two vertices of $S_{i - 1} \cup S_i \cup S_{i + 1}$ are not neighbors of $x$. If $i \in \{0, d\}$, then $S_{i - 1} \cup S_i \cup S_{i + 1}$ has three vertices and contains the edge $p_0 p_1$ or $p_{d - 1} p_d$, so at least one of these three vertices is not a neighbor of $x$. Therefore, for each $x \in V(G)$, we have
\begin{equation}\label{eq:nbS}
    |N_G(x) \cap S| \le \begin{cases}
        2, & \text{if $x \in V_0 \cup V_d$},\\
        3, & \text{if $x \in V_1 \cup V_{d - 1}$},\\
        4, & \text{otherwise} .
    \end{cases}
\end{equation}

Next, for convenience, let $(u_0, u_1, \ldots, u_{2d - 1}) \coloneqq (p_0, p_1, q_1, p_2, q_2, \ldots, p_{d - 1}, q_{d - 1}, p_d)$, so that $u_h \in V_{\lceil \frac{h}{2} \rceil}$ for each $h \in \{0, 1, \ldots, 2d - 1\}$. Let $\ell \coloneqq \max\{10, d + 2\}$, and for each $h \in \{0, 1, \ldots, 2d - \ell - 1\}$, let $P_h \coloneqq \{u_h, u_{h + \ell}\}$. Since $2d - \ell - 1 < \ell$, the sets $P_0, P_1, \ldots, P_{2d - \ell - 1}$ are pairwise disjoint. Moreover, for each $h \in \{0, 1, \ldots, 2d - \ell - 1\}$, we have $\lceil \frac{h + \ell}{2} \rceil - \lceil \frac{h}{2} \rceil \ge \lfloor \frac{\ell}{2} \rfloor \ge 5$, so the two vertices of $P_h$ lie in two of the layers $V_0, V_1, \ldots, V_d$ whose indices differ by at least five.

If $d = 7$, then let $(\lambda_0, \lambda_1, \lambda_2, \lambda_3) \coloneqq (2, 3, 3, 2)$, while if $d \ge 8$, then let $\lambda_h \coloneqq 4$ for all $h \in \{0, 1, \ldots, d - 3\}$. We consider the sequence of positive numbers obtained from the sequence of vertex degrees of $G$ by replacing $\deg_G(u_h)$ and $\deg_G(u_{h + \ell})$ with the single entry $\frac{1}{\lambda_h} \deg_G(u_h) \deg_G(u_{h + \ell})$ for each $h \in \{0, 1, \ldots, 2d - \ell - 1\}$. If $d = 7$, then this sequence has $w + 4$ entries whose product is $\frac{1}{36} \pi(G)$, while if $d \ge 8$, then it has $w + 3$ entries whose product is $4^{-(d - 2)} \pi(G)$. Let $s$ denote the sum of its entries. By the arithmetic--geometric mean inequality, the desired upper bounds on $\pi(G)$ follow from
\begin{equation}\label{eq:ssuff}
    s \le \begin{cases}
        \frac{w^2 + 4w + 16}{2}, & \text{if $d = 7$},\\
        \frac{w^2 - 2w(d - 9) + (d^2 - 10d + 17)}{2}, & \text{if $d \ge 8$} .
    \end{cases}
\end{equation}

To bound $s$, we first consider the products $a_{u_h} a_{u_{h + \ell}}$ for $h \in \{0, 1, \ldots, 2d - \ell - 1\}$. For each such $h$, any vertices $r \in N_G(u_h) \cap R$ and $r' \in N_G(u_{h + \ell}) \cap R$ lie in two of the layers $V_0, V_1, \ldots, V_d$ whose indices differ by at least three, since $u_h$ and $u_{h + \ell}$ lie in two of these layers whose indices differ by at least five. Hence, $\dist_{G[R]}(r, r') \ge \dist_G(r, r') \ge 3$, and since $u_h$ is closer to $p_0$ than $u_{h + \ell}$, the vertex $r$ is closer to $p_0$ than $r'$.

Let $W$ be the set of all ordered pairs $(r, r')$ of vertices of $R$ such that $\dist_{G[R]}(r, r') \ge 3$ and $r$ is closer to $p_0$ than $r'$, and for each $h \in \{0, 1, \ldots, 2d - \ell - 1\}$, let $W_h$ be the set of all $(r, r') \in W$ such that $r$ is adjacent to $u_h$. Then $a_{u_h} a_{u_{h + \ell}} \le |W_h|$ for each $h \in \{0, 1, \ldots, 2d - \ell - 1\}$, so
\begin{equation}\label{eq:Wsum}
    \sum_{h = 0}^{2d - \ell - 1} \frac{a_{u_h} a_{u_{h + \ell}}}{\lambda_h} \le \sum_{h = 0}^{2d - \ell - 1} \frac{|W_h|}{\lambda_h} = \sum_{(r, r') \in W} \sum_{h \in U_r} \frac{1}{\lambda_h} ,
\end{equation}
where $U_r$ is the set of all $h \in \{0, 1, \ldots, 2d - \ell - 1\}$ such that $u_h$ is adjacent to $r$, for each $r \in R$.

Next, we show that for each $(r, r') \in W$, the inner sum on the right-hand side of \eqref{eq:Wsum} is at most one. If $d \ge 8$, then $|U_r| \le 4$ by \eqref{eq:nbS}, while $\lambda_h = 4$ for all $h \in \{0, 1, \ldots, d - 3\}$, so the inner sum is indeed at most one. Now, suppose that $d = 7$. In this case, $(u_0, u_1, u_2, u_3) = (p_0, p_1, q_1, p_2)$, and since $p_0 q_1$ and $p_1 p_2$ are edges and $G$ is triangle-free, we have $|U_r| \le 2$ for each $r \in R$. Together with $\lambda_h \ge 2$ for all $h \in \{0, 1, 2, 3\}$, this shows that the inner sum is again at most one. Consequently, \eqref{eq:Wsum} implies that
\begin{equation}\label{eq:sumW}
    \sum_{h = 0}^{2d - \ell - 1} \frac{a_{u_h} a_{u_{h + \ell}}}{\lambda_h} \le |W| .
\end{equation}
Moreover, $|W|$ does not exceed the number of unordered pairs of distinct vertices of $R$ at distance at least three in $G[R]$, so Lemma~\ref{lm:distantpairs} applied to $G[R]$ yields
\begin{equation}\label{eq:Wbound}
    2e_G(R) + |W| \le \frac{|R|^2}{2} .
\end{equation}
By \eqref{eq:sumW} and \eqref{eq:Wbound}, we obtain
\begin{equation}\label{eq:farpairs}
    2e_G(R) + \sum_{h = 0}^{2d - \ell - 1} \frac{a_{u_h} a_{u_{h + \ell}}}{\lambda_h} \le \frac{|R|^2}{2} .
\end{equation}
We now split the rest of the proof into two cases, depending on whether $d = 7$ or $d \ge 8$.

\medskip\noindent
\textbf{Case 1:} $d = 7$.

In this case, we have $\ell = 10$, $P_0 = \{p_0, q_5\}$, $P_1 = \{p_1, p_6\}$, $P_2 = \{q_1, q_6\}$ and $P_3 = \{p_2, p_7\}$. Moreover, $|R| = w - 6$, so $w \ge 6$. By \eqref{eq:nbS}, we get
\begin{equation}\label{eq:P0}
    \frac{\deg_G(p_0) \deg_G(q_5)}{2} \le \frac{(2 + a_{p_0})(4 + a_{q_5})}{2} = 4 + 2a_{p_0} + a_{q_5} + \frac{a_{p_0} a_{q_5}}{2} .
\end{equation}
Analogously, we can obtain
\begin{align}
    \frac{\deg_G(p_1) \deg_G(p_6)}{3} &\le 3 + a_{p_1} + a_{p_6} + \frac{a_{p_1} a_{p_6}}{3} , \label{eq:P1}\\
    \frac{\deg_G(q_1) \deg_G(q_6)}{3} &\le 3 + a_{q_1} + a_{q_6} + \frac{a_{q_1} a_{q_6}}{3} , \label{eq:P2}\\
    \frac{\deg_G(p_2) \deg_G(p_7)}{2} &\le 4 + a_{p_2} + 2a_{p_7} + \frac{a_{p_2} a_{p_7}}{2} . \label{eq:P3}
\end{align}
Again by \eqref{eq:nbS}, each of the remaining six vertices $x \in \{q_2, p_3, q_3, p_4, q_4, p_5\}$ of $S$ satisfies $\deg_G(x) \le 4 + a_x$. By summing these inequalities with \eqref{eq:P0}--\eqref{eq:P3} and $\sum_{x \in R} \deg_G(x) = 2e_G(R) + e_G(R, S)$, and by using $\sum_{x \in S} a_x = e_G(R, S)$, we obtain
\begin{equation}\label{eq:s7}
    s \le 38 + 2e_G(R) + 2e_G(R, S) + a_{p_0} + a_{p_7} + \sum_{h = 0}^{3} \frac{a_{u_h} a_{u_{h + 10}}}{\lambda_h}.
\end{equation}

It further follows from \eqref{eq:nbS} that every vertex of $R$ has at most four neighbors in $S$, while every vertex of $R$ adjacent to $p_0$ or $p_7$ lies in $V_1 \cup V_6 \cup V_7$ and therefore has at most three neighbors in $S$. Since no vertex is adjacent to both $p_0$ and $p_7$, we get $e_G(R, S) \le 4|R| - a_{p_0} - a_{p_7}$. Thus, by combining this bound with \eqref{eq:s7} and \eqref{eq:farpairs}, we obtain
\[
    s \le 38 + \frac{|R|^2}{2} + e_G(R, S) + 4|R| \le 38 + \frac{|R|^2}{2} + 8|R| = \frac{w^2 + 4w + 16}{2} .
\]
Therefore, \eqref{eq:ssuff} holds, which proves the first inequality of \textbf{(i)}.

To prove the second inequality of \textbf{(i)}, let $b_h \coloneqq \frac{1}{\lambda_h} \deg_G(u_h) \deg_G(u_{h + 10})$ for each $h \in \{0, 1, 2, 3\}$, and let $\alpha$ be the arithmetic mean of the degrees of the $w$ vertices of $G$ that do not lie in any of the sets $P_0, P_1, P_2, P_3$. Then $s = w\alpha + \sum_{h = 0}^{3} b_h$ and $w\alpha \le 2|E(G)|$. Moreover, the product of the degrees of these $w$ vertices is $\frac{\pi(G)}{36 \, b_0 b_1 b_2 b_3}$, so Lemma~\ref{lm:degprod} and the arithmetic--geometric mean inequality give
\begin{equation}\label{eq:tau7}
    \tau(G) \le \frac{\pi(G)}{|E(G)|} \le \frac{36 \alpha^w}{|E(G)|} \prod_{h = 0}^{3} b_h \le \frac{72}{w} \alpha^{w - 1} \prod_{h = 0}^{3} b_h .
\end{equation}
The sequence consisting of $w - 1$ entries equal to $\alpha$ and the entries $b_0, b_1, b_2, b_3$ has $w + 3$ entries, and by \eqref{eq:ssuff}, the sum of its entries is $(w - 1)\alpha + \sum_{h = 0}^{3} b_h \le s \le \frac{w^2 + 4w + 16}{2}$. Thus, the arithmetic--geometric mean inequality gives $\alpha^{w - 1} \prod_{h = 0}^{3} b_h \le \big( \frac{w^2 + 4w + 16}{2(w + 3)} \big)^{w + 3}$, and the second inequality of~\textbf{(i)} follows from \eqref{eq:tau7}.

\medskip\noindent
\textbf{Case 2:} $d \ge 8$.

In this case, we have $\ell = d + 2$. Let $h \in \{0, 1, \ldots, d - 3\}$. It is not difficult to see that at least one of the two vertices of $P_h$ lies in $V_2 \cup V_3 \cup \cdots \cup V_{d - 2}$. Let $x$ be such a vertex, and let $y$ be the other vertex of $P_h$. Moreover, let
\[
    c \coloneqq \begin{cases}
        2, & \text{if $h \in \{0, d - 3\}$},\\
        3, & \text{if $h \in \{1, 2, d - 5, d - 4\}$},\\
        4, & \text{otherwise} .
    \end{cases}
\]
Then \eqref{eq:nbS} gives $|N_G(x) \cap S| \le 4$ and $|N_G(y) \cap S| \le c$, so
\begin{equation}\label{eq:Ph}
    \frac{\deg_G(x) \deg_G(y)}{4} \le \frac{(4 + a_x)(c + a_y)}{4} \le c + a_x + a_y + \frac{a_x a_y}{4} .
\end{equation}
Again by \eqref{eq:nbS}, each of the remaining four vertices $x \in \{u_{d - 2}, u_{d - 1}, u_d, u_{d + 1}\}$ of $S$ satisfies $\deg_G(x) \le 4 + a_x$. By summing these inequalities with \eqref{eq:Ph} over all $h \in \{0, 1, \ldots, d - 3\}$ and $\sum_{x \in R} \deg_G(x) = 2e_G(R) + e_G(R, S)$, and by using $\sum_{x \in S} a_x = e_G(R, S)$, we obtain
\begin{equation}\label{eq:s8}
    s \le 4d + 2e_G(R) + 2e_G(R, S) + \sum_{h = 0}^{d - 3} \frac{a_{u_h} a_{u_{h + \ell}}}{\lambda_h} .
\end{equation}

Finally, every vertex of $R$ has at most four neighbors in $S$ by \eqref{eq:nbS}, so $e_G(R, S) \le 4|R|$. By combining this bound with \eqref{eq:s8} and \eqref{eq:farpairs}, we conclude that
\[
    s \le 4d + \frac{|R|^2}{2} + 8|R| = \frac{w^2 - 2w(d - 9) + (d^2 - 10d + 17)}{2} ,
\]
since $|R| = w - d + 1$. Therefore, \eqref{eq:ssuff} holds, which proves \textbf{(ii)}.
\end{proof}

\noindent
We are now ready to treat diameters at least seven.

\begin{proposition}\label{pr:large}
Let $G$ be a 2-connected triangle-free graph of diameter $d \ge 7$ and excess $w \in \mathbb{N}_0$. Then $\tau(G) < \tau(F_w)$.
\end{proposition}

\begin{proof}
We split the proof into two cases, depending on whether $d = 7$ or $d \ge 8$.

\medskip\noindent
\textbf{Case 1:} $d = 7$.

In this case, Lemma~\ref{lm:layers} implies that $G$ has at least $14$ vertices, so $w \ge 6$. Hence, Lemma~\ref{lm:Dw} gives $\tau(F_w) \ge \frac{w + 1}{4(w + 4)} \left( \frac{w + 4}{2} \right)^{w + 3} \ge \frac{7}{40} \left( \frac{w + 4}{2} \right)^{w + 3}$. First, suppose that $w \le 36$. By Corollary~\ref{cr:twoconn}, we have $\tau(G) \le 2^{-7} \pi(G)$. By combining this bound with the first inequality of Lemma~\ref{lm:pairbound}\textbf{(i)} and the inequality $e^x \ge 1 + x$, which holds for all $x \in \mathbb{R}$, we obtain
\begin{align*}
    \tau(G) &\le \frac{9}{32} \left( \frac{w^2 + 4w + 16}{2(w + 4)} \right)^{w + 4} = \frac{9(w + 4)}{64} \left( 1 - \frac{4}{w + 4} + \frac{16}{(w + 4)^2} \right)^{w + 4} \left( \frac{w + 4}{2} \right)^{w + 3}\\
    &\le \frac{9(w + 4)}{64} \exp\left( -4 + \frac{16}{w + 4} \right) \left( \frac{w + 4}{2} \right)^{w + 3} .
\end{align*}

Let $f \colon [6, 36] \to \mathbb{R}$ be given by $f(x) \coloneqq \frac{9(x + 4)}{64} \exp(-4 + \frac{16}{x + 4})$, so that $\tau(G) \le f(w) \left( \frac{w + 4}{2} \right)^{w + 3}$. For each $x \in (6, 36)$, the derivative $f'(x)$ has the same sign as $x - 12$, so $f$ attains its maximum at $6$ or $36$. Since $e^{\frac{12}{5}} > 9$ and $e^{\frac{18}{5}} > 36$, both $f(6) = \frac{45}{32} e^{-\frac{12}{5}}$ and $f(36) = \frac{45}{8} e^{-\frac{18}{5}}$ are less than $\frac{5}{32}$. Therefore, $\tau(G) < \frac{5}{32} \left( \frac{w + 4}{2} \right)^{w + 3} < \frac{7}{40} \left( \frac{w + 4}{2} \right)^{w + 3} \le \tau(F_w)$.

Now, suppose that $w \ge 37$. The second inequality of Lemma~\ref{lm:pairbound}\textbf{(i)} and the inequality $e^x \ge 1 + x$, which holds for all $x \in \mathbb{R}$, give
\begin{align*}
    \tau(G) &\le \frac{72}{w} \left( \frac{w^2 + 4w + 16}{2(w + 3)} \right)^{w + 3} = \frac{72}{w} \left( 1 - \frac{3}{w + 3} + \frac{16}{(w + 3)(w + 4)} \right)^{w + 3} \left( \frac{w + 4}{2} \right)^{w + 3}\\
    &\le \frac{72}{w} \exp\left( -3 + \frac{16}{w + 4} \right) \left( \frac{w + 4}{2} \right)^{w + 3} .
\end{align*}
Since $\frac{72}{w} < 2$, $\frac{16}{w + 4} < \frac{2}{5}$ and $e^{\frac{13}{5}} > 12$, it follows that
\[
    \tau(G) < 2 e^{-\frac{13}{5}} \left( \frac{w + 4}{2} \right)^{w + 3} < \frac{1}{6} \left( \frac{w + 4}{2} \right)^{w + 3} < \frac{7}{40} \left( \frac{w + 4}{2} \right)^{w + 3} \le \tau(F_w) .
\]

\medskip\noindent
\textbf{Case 2:} $d \ge 8$.

By Lemma~\ref{lm:layers}, the graph $G$ has at least $2d$ vertices, so $w \ge d - 1 \ge 7$. Hence, Lemma~\ref{lm:Dw} gives $\tau(F_w) \ge \frac{w + 1}{4(w + 4)} \left( \frac{w + 4}{2} \right)^{w + 3} \ge \frac{2}{11} \left( \frac{w + 4}{2} \right)^{w + 3}$. Moreover, $w \ge d - 1$ implies $2w - d + 2 \ge w + 1$, so
\begin{equation}\label{eq:quad}
\begin{split}
    w^2 - 2w(d - 9) + (d^2 - 10d + 17) &= (w + 1)^2 - (d - 8)(2w - d + 2)\\
    &\le (w + 1)^2 \left( 1 - \frac{d - 8}{w + 1} \right) .
\end{split}
\end{equation}
By Corollary~\ref{cr:twoconn}, we have $\tau(G) \le 2^{-d} \pi(G)$. By combining this bound with Lemma~\ref{lm:pairbound}\textbf{(ii)} and~\eqref{eq:quad}, we obtain
\begin{equation}\label{eq:tau8}
\begin{split}
    \tau(G) &\le 2^{d - 4} \left( \frac{w^2 - 2w(d - 9) + (d^2 - 10d + 17)}{2(w + 3)} \right)^{w + 3}\\
    &\le 2^{d - 4} \left( \frac{(w + 1)^2}{2(w + 3)} \right)^{w + 3} \left( 1 - \frac{d - 8}{w + 1} \right)^{w + 3}\\
    &= 2^{d - 4} \, \frac{\big( 1 - \frac{2}{w + 3} \big)^{2(w + 3)}}{\big( 1 + \frac{1}{w + 3} \big)^{w + 3}} \left( 1 - \frac{d - 8}{w + 1} \right)^{w + 3} \left( \frac{w + 4}{2} \right)^{w + 3} .
\end{split}
\end{equation}

Since $d \ge 8$, the inequality $e^x \ge 1 + x$, which holds for all $x \in \mathbb{R}$, gives
\begin{align}
    \left( 1 - \frac{2}{w + 3} \right)^{2(w + 3)} &\le e^{-4} , \label{eq:e4}\\
    \left( 1 - \frac{d - 8}{w + 1} \right)^{w + 3} &\le \exp\left( -\frac{(d - 8)(w + 3)}{w + 1} \right) \le e^{-(d - 8)} \le 2^{-(d - 8)} , \label{eq:ed8}
\end{align}
while Bernoulli's inequality gives
\begin{equation}\label{eq:bern}
    \left( 1 + \frac{1}{w + 3} \right)^{w + 3} > 2 .
\end{equation}
By combining \eqref{eq:tau8} with \eqref{eq:e4}--\eqref{eq:bern}, and by using $e^4 > 44$, we obtain
\begin{align*}
    \tau(G) &< 2^{d - 4} \cdot \frac{e^{-4}}{2} \cdot 2^{-(d - 8)} \left( \frac{w + 4}{2} \right)^{w + 3} = \frac{8}{e^4} \left( \frac{w + 4}{2} \right)^{w + 3}\\
    &< \frac{2}{11} \left( \frac{w + 4}{2} \right)^{w + 3} \le \tau(F_w) . \qedhere
\end{align*}
\end{proof}

\noindent
Proposition~\ref{pr:large} now allows us to complete the proof of Theorem~\ref{th:main}.

\begin{proof}[Proof of Theorem~\ref{th:main} for $d \ge 7$]
For $d \ge 7$ and $n \ge d + 1$, let $G \in \mathcal{G}_3(n, d)$ be nonbipartite and let $w \coloneqq n - d - 1$. Every 2-connected nonbipartite triangle-free graph $H$ satisfies $\tau(H) < \tau(F_{w(H)})$ by Propositions~\ref{th:medium} and~\ref{pr:large}, while $\tau(F_{w(H)}) \le \beta(w(H))$ by Lemma~\ref{lm:beta}. Thus, Lemma~\ref{lm:reduction} gives $\tau(G) < \beta(w)$. If $w \ne 10$, then attaching a path of length $d - 4$ to a vertex of $F_w$ of eccentricity four yields a graph in $\mathcal{B}(n, d)$ with $\beta(w)$ spanning trees. If $w = 10$, then attaching a path of length $d - 5$ to a vertex of $\overline{\mathcal{K}}(1, 2, 5, 5, 2, 1)$ of eccentricity five again yields a graph in $\mathcal{B}(n, d)$ with $\beta(w)$ spanning trees. In both cases, $G$ does not maximize the number of spanning trees over $\mathcal{G}_3(n, d)$.
\end{proof}

\section{Conclusion}\label{sc:conclusion}

By Theorem~\ref{th:main}, every extremal graph in Problem~\ref{pr:main} is bipartite. Thus, Table~\ref{tab:bipartite} gives all extremal graphs. For all $r \ge 3$, $d \ge 2$ and $n \ge d + 1$, let $\mathcal{G}_r(n, d)$ be the set of $K_r$-free graphs of order $n$ and diameter $d$, which agrees with the earlier definition of $\mathcal{G}_3(n, d)$. Then, for all $d \ge 2$ and $n \ge d + 1$, we clearly have
\[
    \mathcal{B}(n, d) \subseteq \mathcal{G}_3(n, d) \subseteq \mathcal{G}_4(n, d) \subseteq \mathcal{G}_5(n, d) \subseteq \cdots \subseteq \mathcal{G}(n, d) .
\]

It is natural to consider the problem of maximizing the number of spanning trees over $\mathcal{G}_r(n, d)$. For $d = 2$, this problem can be solved as follows. The case $n < r$ is trivial, with $K_n - e$ being the unique extremal graph. Suppose now that $n\ge r$, and let $T_{r-1}(n)$ denote the Tur\'an graph of order $n$ with $r-1$ parts. By Tur\'an's theorem, every other graph in $\mathcal{G}_r(n,2)$ has fewer edges than $T_{r-1}(n)$. Moreover, Petingi and Rodriguez~\cite[Theorem~14]{PeRod2002} showed that every almost-regular complete multipartite graph is the unique maximizer of the number of spanning trees among all graphs of its order and size. Since adding an edge to a connected graph strictly increases its number of spanning trees, it follows that $T_{r-1}(n)$, which has diameter two, is the unique extremal graph over $\mathcal{G}_r(n,2)$.

We now describe how the problem over $\mathcal{G}_r(n, d)$ for $r \ge 4$ relates to the problems over $\mathcal{G}_3(n, d)$ and $\mathcal{G}(n, d)$. To this end, let $r \ge 4$, $d \ge 2$ and $n \ge d + 1$. Also, let $w \coloneqq n - d - 1$, and assume that $w \ge 1$, since $P_{d + 1}$ is the only graph of order $d + 1$ and diameter $d$. We first show that the maximum number of spanning trees over $\mathcal{G}_r(n, d)$ is strictly greater than that over $\mathcal{G}_3(n, d)$. Let $G$ be an extremal graph over $\mathcal{G}_3(n, d)$, let $v$ be an endpoint of a diametral path of $G$, and let $V_0, V_1, \ldots, V_d$ be the distance layers of $G$ from $v$. Since $n > d + 1$ and $V_0 = \{v\}$, there exist $i \in [d]$ and distinct vertices $x, y \in V_i$. Let $u \in V_{i - 1}$. As $G$ is triangle-free, two of the vertices $x$, $y$ and $u$ are nonadjacent, and we let $G'$ be the graph obtained from $G$ by joining them. Clearly, $G'$ is a $K_4$-free graph of the same order and diameter as $G$, so $G' \in \mathcal{G}_r(n, d)$ and $\tau(G') > \tau(G)$.

On the other hand, every clique of a graph $G \in \mathcal{G}(n, d)$ contains at most two vertices of any diametral path of $G$, so $G$ has clique number at most $n - d + 1$. Hence, $\mathcal{G}_r(n, d) = \mathcal{G}(n, d)$ whenever $r \ge n - d + 2$, in which case the problem over $\mathcal{G}_r(n, d)$ coincides with the problem over $\mathcal{G}(n, d)$ posed in \cite{XuDamXu2026}. This leads to the following extension of Problem~\ref{pr:main}.

\begin{problem}
Let $r \ge 4$, $d \ge 3$ and $n \ge d + 1$. Determine the maximum number of spanning trees over $\mathcal{G}_r(n, d)$, together with the corresponding extremal graphs.
\end{problem}

\section*{Declarations}

\noindent\textbf{Generative AI and AI-assisted technologies.}
The authors used ChatGPT and Claude for mathematical exploration, including the development of proof strategies and preliminary arguments, and to assist with the writing and editing of this paper. The mathematical arguments presented in this paper were critically reviewed and verified by the authors, who take full responsibility for its content.

\medskip
\noindent\textbf{Funding.}
This research received no specific funding.

\medskip
\noindent\textbf{Conflict of interest.}
The authors declare that they have no conflict of interest.

\medskip
\noindent\textbf{Data and code availability.}
No datasets were generated or analyzed during this research. A part of the proof of Lemma~\ref{lm:midcompare} relies on a short \texttt{SageMath} script, whose code is given within the proof itself.

\end{document}